\documentclass[11pt]{article}
\usepackage[letterpaper,margin=1in]{geometry}
\usepackage[T1,OT1]{fontenc}
\usepackage[protrusion=false]{microtype}
\usepackage{amsfonts,amssymb,mathtools,amsthm}
\usepackage{graphicx}
\usepackage[section]{algorithm}
\floatstyle{ruled}
\usepackage{algorithmicx}
\usepackage{algpseudocode}
\usepackage{needspace}
\usepackage{placeins}
\usepackage[hidelinks]{hyperref}
\usepackage{xurl}
\numberwithin{equation}{section}
\newtheorem{theorem}{Theorem}[section]
\newtheorem{assumption}[theorem]{Assumption}
\newtheorem{proposition}[theorem]{Proposition}
\newtheorem{lemma}[theorem]{Lemma}
\algrenewcommand\algorithmicrequire{\textbf{Input:}}
\algrenewcommand\algorithmicensure{\textbf{Output:}}
\newcommand{\R}{\mathbb R}
\newcommand{\cM}{\mathcal M}
\newcommand{\cR}{\mathcal R}
\newcommand{\cT}{\mathcal T}
\newcommand{\cJ}{\mathcal{J}}
\newcommand{\cF}{\mathcal F}
\newcommand{\cI}{\mathcal I}
\newcommand{\norm}[2][]{\left\lVert#2\right\rVert_{#1}}
\newcommand{\inner}[2]{\left\langle#1,#2\right\rangle}

\newcommand{\nm}[1]{\norm[\cM]{#1}}
\newcommand{\ip}[2]{\inner{#1}{#2}_{\cM}}

\makeatletter
\renewenvironment{proof}[1][\proofname]
  {\par\smallskip\noindent\textit{#1\@addpunct{.}}\enspace\ignorespaces}
  {\par\smallskip}
\makeatother

\newcommand{\keywords}[1]{\gdef\paperkeywords{#1}}
\newcommand{\subclass}[1]{\gdef\paperclasses{#1}}
\AddToHook{env/abstract/after}{%
  \begingroup\small
  \def\and{\unskip;\space\ignorespaces}%
  \par
  \noindent\textbf{MSC 2020:} \paperclasses.\par
  \endgroup}

\let\originalresizebox\resizebox
\newcommand{\fittedtable}[3]{%
  \setlength{\tabcolsep}{6pt}%
  \originalresizebox{#1}{#2}{#3}}
\AddToHook{env/table/begin}{\let\resizebox\fittedtable}

\title{A sieving technique for exploiting solution sparsity in HPR-LP}
\author{
Kaihuang Chen\textsuperscript{1}
\and
Defeng Sun\textsuperscript{1}
\and
Yancheng Yuan\textsuperscript{1}
\and
Guojun Zhang\textsuperscript{1}
\and
Xiangyu Zhang\textsuperscript{1}
\and
Xinyuan Zhao\textsuperscript{2}
}
\date{%
\small
\textsuperscript{1}Department of Applied Mathematics,
The Hong Kong Polytechnic University, Hung Hom, Hong Kong.\\
{\fontencoding{T1}\ttfamily \{kaihuang.chen, guojun.zhang, xiangyu.zhang\}@connect.polyu.hk}\\
{\fontencoding{T1}\ttfamily \{defeng.sun, yancheng.yuan\}@polyu.edu.hk}\\[0.5em]
\textsuperscript{2}Department of Mathematics,
Beijing University of Technology, Beijing, P.R. China.\\
{\fontencoding{T1}\ttfamily xyzhao@bjut.edu.cn}}
\hypersetup{pdftitle={A sieving technique for exploiting solution sparsity in HPR-LP},
  pdfauthor={Kaihuang Chen, Defeng Sun, Yancheng Yuan, Guojun Zhang, Xiangyu Zhang, Xinyuan Zhao}}

\begin{document}
\maketitle

\begingroup
\begin{abstract}
In this paper, we propose a sieving technique to accelerate
HPR-LP, an implementation of the Halpern Peaceman--Rachford
(HPR) method for solving large-scale linear programs (LPs).
The proposed technique exploits solution sparsity to reduce
the computational cost per iteration.
Specifically, we use intermediate HPR outputs to form reduced
LPs for subsequent iterations by temporarily fixing selected
variables at their bounds or removing selected constraints
with zero multipliers.
We prove that even when the reduced LPs are infeasible or
unbounded, sieving preserves convergence and the nonergodic
\(O(1/k)\) bound on the Karush--Kuhn--Tucker (KKT) residual
of the original LP, where \(k\) counts both full and sieved steps.
Numerical experiments on three benchmark collections show that
incorporating sieving into HPR-LP-C yields overall speedups
ranging from \(\boldsymbol{2.26\times}\) to
\(\boldsymbol{7.17\times}\), measured by the shifted geometric
mean of solve times, with a maximum speedup of
\(\boldsymbol{30.53\times}\).

\par
\subclass{90C05 \and 90C25 \and 47H05 \and 65K05}
\end{abstract}
\endgroup

\section{Introduction}

In this paper, we propose a sieving technique that exploits solution sparsity to accelerate HPR-LP~\cite{chen2026hprlp}, an implementation of the Halpern Peaceman--Rachford (HPR) method for solving large-scale linear programs (LPs) of the form
\begin{equation}
\begin{aligned}
 \min_{x\in\R^n}\quad &\inner{c}{x}\\
 \text{s.t.}\quad &Ax\in K,\quad x\in C,
\end{aligned}
\label{eq:LP}
\end{equation}
where \(c\in\R^n\), \(A\in\R^{m\times n}\), and
\[
 C=\{x\in\R^n:l_v\leq x\leq u_v\},\qquad
 K=\{v\in\R^m:l_c\leq v\leq u_c\}
\]
are boxes with possibly infinite bounds. We assume that
\(\operatorname{nnz}(A)>0\), since for \(A=0\), it suffices to check
whether \(0\in K\) and, if so, minimize the objective over \(C\)
coordinatewise. The dual of~\eqref{eq:LP} in minimization form is
\begin{equation}
 \begin{aligned}
 \min_{y\in\R^m,\,z\in\R^n}\quad
 &\delta_K^*(-y)+\delta_C^*(-z)\\
 \text{s.t.}\quad &A^*y+z=c,
 \end{aligned}
 \label{eq:dual-LP}
\end{equation}
where \(\delta_S^*\) denotes the support function of a set \(S\),
i.e., the convex conjugate of its indicator function \(\delta_S\).

First-order methods (FOMs) have become increasingly popular for
solving large-scale LPs owing to their low per-iteration cost
and suitability for GPU acceleration.
A prominent example is PDLP, developed by
Applegate et al.~\cite{applegate2021practical,applegate2026pdlp},
which combines the primal--dual hybrid gradient (PDHG)
method~\cite{esser2010general,chambolle2011first} with diagonal
preconditioning, adaptive stepsizes, iterate averaging, and restarts.
Two GPU implementations of PDLP, cuPDLP.jl~\cite{lu2025cupdlpjl}
and cuPDLP-C~\cite{lu2023cupdlpc}, have achieved substantial
speedups over CPU-based solvers on large-scale LP benchmarks.
Chen et al.~\cite{chen2026hprlp} subsequently developed HPR-LP,
a GPU-accelerated LP solver based on the semi-proximal HPR
method~\cite{zhang2026hpr,sun2025dppm}, which exhibits better
numerical performance than cuPDLP.jl on large-scale LP benchmarks.
HPR-LP also led to the development of the reflected variant of
restarted Halpern PDHG~\cite{lu2024halpernpdhg} and its GPU
implementation, cuPDLPx~\cite{lu2025cupdlpx}.
For further discussion of recent advances in GPU-accelerated
FOMs for LPs and the relationships among these methods, we refer
the reader to~\cite{chen2025relationships,baicev2026gpu}.

An appealing feature of HPR-LP is that the underlying HPR method
achieves a nonergodic \(O(1/k)\) bound on the
Karush--Kuhn--Tucker (KKT) residual, where \(k\) denotes the iteration number.
In contrast, standard PDHG generally fails to achieve a uniform
\(O(1/k)\) KKT residual bound for either the last iterate or
the ergodic average~\cite{chen2026admm}.
Furthermore, the \(O(1/k)\) rate achieved by the HPR method is
minimax optimal among deterministic linear-span methods using
the linearized ADMM oracle (one PDHG step per call)~\cite{chen2026admm}.

Given the minimax optimality of the HPR method in this oracle
model, a natural approach to further accelerating HPR-LP is to
reduce its computational cost per iteration while preserving
the \(O(1/k)\) KKT residual bound.
The computational cost of each HPR-LP iteration is dominated by
two matrix--vector multiplications, one with \(A\) and the other
with \(A^*\), which together process \(2\operatorname{nnz}(A)\)
nonzero entries.
For extremely large LPs, even a highly sparse constraint matrix
can contain billions of nonzero entries.
For example, the original constraint matrix of
\mbox{\nolinkurl{tsp-gaia-100m}} from the collection of
Applegate et al.~\cite{applegate2026pdlp} contains \(6.34\)
billion nonzero entries (see Table~\ref{tab:sizes-hinder}).
Consequently, a single HPR-LP iteration on this matrix would
process approximately \(12.7\) billion nonzero entries.
At this scale, matrix--vector multiplications can pose a
significant computational bottleneck even on a GPU.

This bottleneck can be alleviated by exploiting two forms of
solution sparsity.
At a basic optimal solution of~\eqref{eq:LP}, at most
\(\operatorname{rank}(A)\) variables lie strictly between their
bounds, and the multipliers of inactive constraints vanish by
complementary slackness.
The contribution to \(Ax\) from variables fixed at their bounds
can be reused across iterations, while rows of \(A\) corresponding
to zero multipliers can be omitted when computing \(A^*y\).
A classical strategy for exploiting the first form of sparsity
is to maintain a working set of variables.
In linear programming, column generation~\cite{lubbecke2005selected}
selects additional columns based on reduced costs computed from
a dual solution of the restricted master problem.
Early applications include the cutting stock
problem~\cite{kantorovich1951cutting} and the multicommodity
flow problem~\cite{ford1958suggested}.
Bixby et al.~\cite{bixby1992very} later applied \emph{sifting},
a variant of column generation, to a large-scale LP arising
from airline crew scheduling.
In unconstrained optimization, safe screening~\cite{fercoq2015mind}
and adaptive sieving~\cite{yuan2022dimension,yuan2025adaptive}
also exploit solution sparsity to reduce the problem dimension.

The second form of sparsity motivates a complementary strategy
of maintaining a working set of constraints.
Row generation~\cite{spliet2024simple} starts with a subset of
constraints and progressively adds those violated by the solution
of the current LP relaxation.
Muter et al.~\cite{muter2013simultaneous} developed a simultaneous
column-and-row generation method for LPs in which the introduction
of new columns gives rise to additional constraints.
Constraint reduction has also been used to lower the per-iteration
cost of interior-point methods.
For LPs with many inequality constraints,
Tits et al.~\cite{tits2006constraint} proposed forming the normal
equation matrix using only a subset of the dual constraints,
including those closest to being active.

The classical column and row generation methods described above
typically start with a feasible restricted LP and a bounded
relaxation, respectively.
Constructing small initial working sets that satisfy these
requirements can be challenging in practice.
Moreover, both methods typically solve the current restricted
or relaxed LP to optimality before updating the working set.
Hence, applying these methods directly to accelerate HPR-LP
may incur substantial initialization costs and require a large
number of HPR iterations between successive working-set updates.
Since the LP changes with each update, the convergence guarantees
for individual subproblems do not directly yield an \(O(1/k)\)
bound on the KKT residual of the original LP in terms of the
total iteration count.

A natural alternative is to update the working sets during
the HPR iterations by exploiting the sparsity of intermediate
HPR outputs.
This allows subsequent iterations to be performed at a lower
cost without requiring a separate LP solve at each update.
However, intermediate HPR outputs need not be primal or dual
feasible.
Consequently, fixing variables at their current bounds may
render the reduced LP infeasible, while removing constraints
with zero multipliers may render it unbounded.
In either case, the reduced LP has no KKT point, so the standard
convergence analysis of HPR does not apply directly.
The challenge is therefore to exploit such sparsity while
preserving the nonergodic \(O(1/k)\) bound on the KKT residual
of the original LP.

To address this challenge, we propose a sieving technique for
HPR-LP that exploits the sparsity of intermediate HPR outputs
without requiring the reduced LPs to have optimal solutions.
The proposed technique is derived from our iteration complexity
analysis of the more general Halpern-accelerated semidefinite
proximal point algorithm (HsPPA)~\cite{sun2025dppm}.
We organize the HPR iterations into blocks, each beginning
with a \emph{full step} on the original LP.
Based on the output of this step, we form a reduced LP by
temporarily fixing selected variables at their bounds,
removing selected constraints with zero multipliers, or both.
The subsequent \emph{sieved steps} use a smaller submatrix
of \(A\) and its transpose, thereby reducing the cost of the
two matrix--vector products. The key to our analysis is that, by construction, the full
and sieved HPR updates coincide when evaluated at the initial
iterate of each block.
This agreement allows us to bound the subsequent sieving error
by the displacement of the iterates from the initial iterate
of the block.
Using only information available at the full step, we derive
a computable rule for determining the number of sieved steps
that preserves the nonergodic \(O(1/k)\) bound on the KKT
residual of the original LP, where \(k\) counts both full
and sieved steps. A preliminary version of our sieving technique has been
incorporated into both NVIDIA cuOpt~26.10%
\footnote{\url{https://github.com/NVIDIA/cuopt/pull/2067}}
and cuPDLP-C+.%
\footnote{\url{https://github.com/yuemanxirou/cuPDLP-C-plus/blob/main/docs/dynamic-reduction.md}}
Our main contributions are summarized as follows.

\begin{enumerate}
\item \textbf{A general sieving framework with convergence guarantees.}
We develop a general sieving framework for solving monotone
inclusions with HsPPA and establish a nonergodic \(O(1/k)\)
bound on the fixed-point residual.
When the family of resolvents is finite, we further establish
global convergence of the computed outputs to a solution of
the original inclusion. This assumption holds automatically for the proposed sieving technique for HPR-LP. In this case, we establish convergence of the entire sequence of computed outputs to a KKT point of the original LP whenever one exists, together with a nonergodic \(O(1/k)\) bound on the original KKT residual at every computed output. These guarantees require no feasibility or boundedness assumptions on the reduced LPs.

\item \textbf{Efficient implementation.}
By exploiting the structure of the Halpern updates, we derive
an equivalent recursive formulation of the sieved HPR steps.
Based on this formulation, we develop an efficient implementation
of sieving in HPR-LP that requires only one multiplication by
a smaller submatrix of \(A\) and one by its transpose per
sieved step.

\item \textbf{Numerical performance.}
We implement the proposed sieving technique in HPR-LP-C and
evaluate its effectiveness on three benchmark collections of LPs.
Compared with HPR-LP-C without sieving, the resulting solver
achieves speedups of up to \(\boldsymbol{30.53\times}\) on
large-scale instances.
The overall speedups, measured by the shifted geometric mean
of solve times, range from \(\boldsymbol{2.26\times}\) to
\(\boldsymbol{7.17\times}\).

\end{enumerate}

\medskip
\noindent\textbf{Organization.} The remainder of the paper is organized as follows.
Section~\ref{sec:preliminaries} reviews the HPR method for LPs.
Section~\ref{sec:algorithm} presents the proposed sieving technique
and the main theoretical results.
Section~\ref{sec:implementation} describes the implementation of
sieving in HPR-LP.
Section~\ref{sec:main-global-numerical} reports the numerical results,
and Section~\ref{sec:conclusion} concludes the paper.
Appendix~\ref{app:sieved-dppa} presents and analyzes HsPPA with
sieving for general monotone inclusion problems, and
Appendix~\ref{app:instance-sizes} gives further details on the
test instances.

\medskip
\noindent\textbf{Notation.}
For a positive integer $n$, let $[n]:=\{1,\ldots,n\}$.
For $A\in\R^{m\times n}$, let $A^*$ denote its transpose and
$\operatorname{nnz}(A)$ the number of its nonzero entries.
For $I\subseteq[m]$ and $J\subseteq[n]$, write
$\overline I:=[m]\setminus I$ and $\overline J:=[n]\setminus J$.
Subscripts on vectors indicate the corresponding subvectors.
We denote by $A_{I,J}$ the submatrix of $A$ with rows indexed
by $I$ and columns indexed by $J$, and by $A_{I,J}^*$ its transpose.
A colon denotes all indices in the corresponding dimension.
The symbol $\mathrm I_d$ denotes the $d\times d$ identity matrix.
Unless otherwise specified, vector norms are Euclidean and
matrix norms are spectral. For a self-adjoint positive semidefinite
linear operator $\cM$, we write $\ip{u}{v}:=\inner{\cM u}{v}$,
$\nm{u}:=\sqrt{\ip{u}{u}}$, and
$\operatorname{dist}_{\cM}(u,Z):=\inf_{v\in Z}\nm{u-v}$
for any nonempty set $Z$. For a nonempty closed convex set $C$,
let $\Pi_C$ denote the Euclidean projection onto $C$.

\section{Preliminaries}
\label{sec:preliminaries}
In this section, we review the HPR method with semi-proximal
terms, its resolvent representation, and its convergence
properties. We also derive a nonergodic $O(1/k)$ bound on the
KKT residual. In Section~\ref{sec:algorithm}, we show that
HPR with sieving preserves this rate.

Let $\mathbb W:=\R^m\times\R^n\times\R^n$ and write
$w=(y,z,x)\in\mathbb W$. The KKT system for the primal and dual
LPs~\eqref{eq:LP} and~\eqref{eq:dual-LP} is
\begin{equation}
 0\in Ax^*-\partial\delta_K^*(-y^*),\qquad
 0\in x^*-\partial\delta_C^*(-z^*),\qquad
 A^*y^*+z^*-c=0.
 \label{eq:kkt}
\end{equation}
If $w^*=(y^*,z^*,x^*)$ satisfies~\eqref{eq:kkt}, then $x^*$ and
$(y^*,z^*)$ are optimal solutions of~\eqref{eq:LP}
and~\eqref{eq:dual-LP}, respectively~\cite{rockafellar1970convex}.

\begin{assumption}
\label{ass:kkt}
The KKT system~\eqref{eq:kkt} has a solution.
\end{assumption}

For $\sigma>0$, the augmented Lagrangian of the dual
LP~\eqref{eq:dual-LP} is
\begin{equation}
 L_\sigma^{K,C}(y,z;x)
 :=\delta_K^*(-y)+\delta_C^*(-z)
   +\inner{x}{A^*y+z-c}
   +\frac{\sigma}{2}\norm{A^*y+z-c}^2.
 \label{eq:augmented-Lagrangian}
\end{equation}
Algorithm~\ref{alg:hpr-base} presents the HPR method with
semi-proximal terms~\cite{sun2025dppm,chen2026hprlp}.
Throughout this paper, each block minimization of the augmented
Lagrangian retains only the terms that depend on the block
variable.

\begin{algorithm}[H]
\caption{HPR method with semi-proximal terms for~\eqref{eq:dual-LP}}
\label{alg:hpr-base}
\begin{algorithmic}[1]
\Require $w^0\in\mathbb W$, $\sigma>0$, and a self-adjoint linear
  operator $\cT_1:\R^m\to\R^m$ such that $\cT_1\succeq0$ and
  $AA^*+\cT_1\succ0$.
\Ensure The output sequence $\{\bar w^{k+1}\}_{k\ge0}$, where
  $\bar w^{k+1}=(\bar y^{k+1},\bar z^{k+1},\bar x^{k+1})$.
\For{$k=0,1,\ldots$}
  \State $\displaystyle
    \bar z^{k+1}\gets
    \underset{z\in\R^n}{\arg\min}\;
    L_\sigma^{K,C}(y^k,z;x^k)$.
  \State $\bar x^{k+1}\gets
    x^k+\sigma(A^*y^k+\bar z^{k+1}-c)$.
  \State $\displaystyle
    \bar y^{k+1}\gets
    \underset{y\in\R^m}{\arg\min}
    \left\{
      L_\sigma^{K,C}(y,\bar z^{k+1};\bar x^{k+1})
      +\frac{\sigma}{2}\norm[\cT_1]{y-y^k}^2
    \right\}$.
  \State $\widehat w^{k+1}\gets 2\bar w^{k+1}-w^k$.
  \State $\displaystyle w^{k+1}\gets
    \frac{w^0+(k+1)\widehat w^{k+1}}{k+2}$.
\EndFor
\end{algorithmic}
\end{algorithm}

For nonempty closed boxes $K'\subseteq\R^m$ and $C'\subseteq\R^n$,
we write
\[
 (w^{k+1},\bar w^{k+1})
 =\operatorname{HPR}_{\sigma,K',C'}(w^k,w^0,k)
\]
for one iteration of Algorithm~\ref{alg:hpr-base} with $(K,C)$
replaced by $(K',C')$. To express HPR as a resolvent iteration, we rewrite the KKT
system~\eqref{eq:kkt} as the monotone inclusion $0\in\cT(w^*)$,
where the maximal monotone operator
$\cT:\mathbb W\rightrightarrows\mathbb W$ is defined by
\begin{equation}
 \cT(w):=
 \begin{pmatrix}
  Ax-\partial\delta_K^*(-y)\\
  x-\partial\delta_C^*(-z)\\
  c-A^*y-z
 \end{pmatrix}.
 \label{eq:T}
\end{equation}
Define the self-adjoint positive semidefinite preconditioner
$\cM:\mathbb W\to\mathbb W$ by
\begin{equation}
 \cM:=
 \begin{bmatrix}
  \sigma(AA^*+\cT_1) & 0 & A\\
  0 & 0 & 0\\
  A^* & 0 & \sigma^{-1}\mathrm I_n
 \end{bmatrix}.
 \label{eq:preconditioner}
\end{equation}
Chen et al.~\cite{chen2026hprlp} show that Algorithm~\ref{alg:hpr-base}
is equivalent to the following Halpern-accelerated semidefinite
proximal point algorithm (HsPPA)
\begin{equation}
 \left\{
 \begin{aligned}
  \bar w^{k+1}&=\cJ w^k=(\cM+\cT)^{-1}\cM w^k,\\
  \widehat w^{k+1}&=2\bar w^{k+1}-w^k,\\
  w^{k+1}&=\frac{w^0+(k+1)\widehat w^{k+1}}{k+2},
 \end{aligned}
 \right.
 \qquad k\ge0.
 \label{eq:hpr-dppm}
\end{equation}
Since $K$ and $C$ enter~\eqref{eq:hpr-dppm} only through
$\cT$, sieving changes the resolvent while preserving the
preconditioner $\cM$ and the Halpern update.

\begin{proposition}[Convergence of HPR~{\cite{sun2025dppm}}]
\label{prop:hpr-convergence}
Under Assumption~\ref{ass:kkt}, the output sequence
$\{\bar w^{k+1}\}_{k\ge0}$ generated by
Algorithm~\ref{alg:hpr-base} converges to a KKT point
$w^*\in\cT^{-1}(0)$.
\end{proposition}

Following~\cite{han2018linear}, we define the KKT residual
mapping $\cR:\mathbb W\to\mathbb W$ by
\begin{equation}
 \cR(w):=
 \begin{pmatrix}
  Ax-\Pi_K(Ax-y)\\
  x-\Pi_C(x-z)\\
  c-A^*y-z
 \end{pmatrix}.
 \label{eq:residual}
\end{equation}
Since $s\in\partial\delta_S^*(-v)$ is equivalent to
$s=\Pi_S(s-v)$ for any nonempty closed convex set $S$,
we have $\cR(w)=0$ if and only if $0\in\cT(w)$. The following theorem gives nonergodic $O(1/k)$ bounds on
the resolvent residual at $w^k$ and the KKT residual at
$\bar w^{k+1}$.

\begin{theorem}[Residual bounds for HPR]
\label{thm:hpr-complexity}
Suppose that Assumption~\ref{ass:kkt} holds. Let
$\{(w^k,\bar w^{k+1})\}_{k\ge0}$ be the sequence generated by
Algorithm~\ref{alg:hpr-base}. Then, for every $k\ge0$,
\begin{subequations}
\label{eq:hpr-complexity}
\begin{align}
 \nm{w^k-\bar w^{k+1}}
 &\le\frac{\operatorname{dist}_{\cM}(w^0,\cT^{-1}(0))}{k+1},
 \label{eq:hpr-step-bound}\\
 \norm{\cR(\bar w^{k+1})}
 &\le\sqrt{\norm{\cM}}\,
 \frac{\operatorname{dist}_{\cM}(w^0,\cT^{-1}(0))}{k+1}.
 \label{eq:hpr-residual-bound}
\end{align}
\end{subequations}
\end{theorem}
\begin{proof}
Since $w^k-\widehat w^{k+1}=2(w^k-\bar w^{k+1})$,
\eqref{eq:hpr-step-bound} follows from
\cite[Proposition~2.9(a)]{sun2025dppm} by taking the infimum
over $w^*\in\cT^{-1}(0)$.

For any nonempty closed convex set $S$ and $s\in\partial\delta_S^*(-v)$,
the projection identity following~\eqref{eq:residual} and the
nonexpansiveness of $\mathrm I-\Pi_S$ give
\[
 \norm{u-\Pi_S(u-v)}
 =\norm{(\mathrm I-\Pi_S)(u-v)-(\mathrm I-\Pi_S)(s-v)}
 \le\norm{u-s}.
\]
Applying this inequality to the first two components
of~\eqref{eq:residual} gives $\norm{\cR(w)}\le\norm{g}$
for every $g\in\cT(w)$. Since~\eqref{eq:hpr-dppm} implies
$\cM(w^k-\bar w^{k+1})\in\cT(\bar w^{k+1})$, we obtain
\[
 \norm{\cR(\bar w^{k+1})}
 \le\norm{\cM(w^k-\bar w^{k+1})}
 \le\sqrt{\norm{\cM}}\,\nm{w^k-\bar w^{k+1}}.
\]
Together with~\eqref{eq:hpr-step-bound}, this proves
\eqref{eq:hpr-residual-bound}.\qed
\end{proof}

\section{A sieving technique for HPR methods}
\label{sec:algorithm}

In this section, we present a sieving technique to reduce the
cost of HPR iterations for LPs. The resulting method is a special
case of HsPPA with sieving, which we develop and analyze for
general monotone inclusion problems in Appendix~\ref{app:sieved-dppa}.

An HPR step on the original LP may yield many
variables at their bounds and many constraints with zero
multipliers. By temporarily fixing selected variables and
removing selected constraints, we can perform subsequent HPR
steps on a smaller LP. We show that HPR with sieving retains
the nonergodic $O(1/k)$ bound on the KKT residual of the
original LP at every computed output, where $k$ counts both
full and sieved steps.

The main difficulty is that the current HPR output need not
satisfy the KKT system~\eqref{eq:kkt}. Fixing variables at the
bounds they currently attain may exclude all optimal solutions
of the original LP or even render the reduced LP infeasible.
To control the resulting error, we exploit the HsPPA
representation of HPR in~\eqref{eq:hpr-dppm}. We construct the
reduced LP so that an HPR step on either LP yields the same
output at the current input. This agreement at a single point
allows us to bound the subsequent sieving error by the
displacement of the iterates from that point. We use a
computable upper bound on this displacement to determine how
many sieved steps to take.

Algorithm~\ref{alg:target-progress} groups the HPR iterations
into blocks. Each block $i$ begins with a \emph{full step} at
iteration $k_i$ on the original LP. Unless the algorithm
terminates, \textsc{SelectStepCount} uses the information
available at this step to determine the number $h_i\ge0$ of
subsequent \emph{sieved steps}. If $h_i>0$, \textsc{SelectBoxes}
uses the full output $\bar w^{k_i+1}$ to construct two boxes
$K_i\supseteq K$ and $C_i\subseteq C$. Starting from $w^{k_i+1}$,
we perform $h_i$ HPR iterations on the reduced LP
\[
 \min_{x\in C_i}\ \inner{c}{x}
 \qquad\text{s.t.}\quad Ax\in K_i.
\]
The indices of the full steps satisfy
\[
 k_0=0,\qquad k_{i+1}=k_i+1+h_i,\quad i\ge0.
\]
The anchor $w^0$ and the parameters $\sigma$ and $\cT_1$ remain
fixed throughout. Every Halpern update uses the global iteration
index $k$.

\begin{algorithm}[H]
\caption{HPR method with sieving}
\label{alg:target-progress}
\begin{algorithmic}[1]
\Require $w^0\in\mathbb W$, $\sigma>0$, $\gamma\in(0,1]$,
  and a self-adjoint linear operator $\cT_1:\R^m\to\R^m$
  such that $\cT_1\succeq0$ and $AA^*+\cT_1\succ0$.
\State Initialize $k_0\gets0$ and $D_{-1}\gets0$.
\For{$i=0,1,\ldots$}
  \Statex \hspace{\algorithmicindent}
    \textbf{Full step on the original LP}
  \State $(w^{k_i+1},\bar w^{k_i+1})\gets
    \operatorname{HPR}_{\sigma,K,C}(w^{k_i},w^0,k_i)$.
  \If{$\nm{w^{k_i}-\bar w^{k_i+1}}=0$}
    \State \Return $\bar w^{k_i+1}$.
  \EndIf
  \Statex \hspace{\algorithmicindent}
    \textbf{Determine the number of sieved steps}
  \State $(h_i,D_i)\gets
    \hyperref[alg:choose-step-count]
    {\text{\textsc{SelectStepCount}}}
    \bigl(k_i,w^0,w^{k_i},w^{k_i+1},
    \bar w^{k_i+1},D_{i-1},\gamma\bigr)$.
  \State $k_{i+1}\gets k_i+1+h_i$.
  \Statex \hspace{\algorithmicindent}
    \textbf{Sieved steps on the reduced LP}
  \If{$h_i>0$}
    \State $(K_i,C_i)\gets
      \hyperref[alg:sieving-choose-boxes]
      {\text{\textsc{SelectBoxes}}}(\bar w^{k_i+1},K,C)$.
    \For{$k=k_i+1,\ldots,k_{i+1}-1$}
      \State $(w^{k+1},\bar w^{k+1})\gets
        \operatorname{HPR}_{\sigma,K_i,C_i}(w^k,w^0,k)$.
    \EndFor
  \EndIf
\EndFor
\end{algorithmic}
\end{algorithm}

\subsection{Selecting boxes that preserve the full output}
\label{subsec:full-steps}

In block $i$, let $I^i$ index the constraints to be removed and
let $J_l^i$ and $J_u^i$ index the variables to be fixed at their
lower and upper bounds, respectively.
Algorithm~\ref{alg:sieving-choose-boxes} specifies the admissible
choices. Section~\ref{subsec:sieving-selection} describes a
practical rule for selecting the indices.

\begin{algorithm}[H]
\caption{\textsc{SelectBoxes}}
\label{alg:sieving-choose-boxes}
\begin{algorithmic}[1]
\Require Full output $\bar w^{k_i+1}=(\bar y^{k_i+1},\bar z^{k_i+1},
  \bar x^{k_i+1})$ and original boxes $K,C$.
\Ensure Sieved boxes $K_i,C_i$.
\State Choose index sets $I^i,J_l^i,J_u^i$ satisfying
\begin{equation}
\begin{aligned}
 I^i&\subseteq\{j\in[m]:\bar y_j^{k_i+1}=0\},\\
 J_l^i&\subseteq\{j\in[n]:\bar x_j^{k_i+1}=(l_v)_j\},\\
 J_u^i&\subseteq\{j\in[n]:\bar x_j^{k_i+1}=(u_v)_j\}.
\end{aligned}
\label{eq:sieving-selection}
\end{equation}
\State Set $J^i\gets J_l^i\cup J_u^i$ and construct
\begin{equation}
\begin{aligned}
 K_i&=\{s\in\R^m:(l_c)_j\leq s_j\leq(u_c)_j
       \text{ for all }j\in[m]\setminus I^i\},\\
 C_i&=\{x\in C:x_{J^i}=\bar x^{k_i+1}_{J^i}\}.
\end{aligned}
\label{eq:sieved-boxes}
\end{equation}
\end{algorithmic}
\end{algorithm}

When $h_i=0$, we take all three index sets to be empty, so that
$(K_i,C_i)=(K,C)$.
Let $\cT_{K_i,C_i}$ denote the KKT operator in~\eqref{eq:T}
with $K$ and $C$ replaced by $K_i$ and $C_i$, respectively,
and set $\cJ_i:=(\cM+\cT_{K_i,C_i})^{-1}\cM$.
By~\eqref{eq:hpr-dppm}, the computed output in block $i$ is
\begin{equation}
 \bar w^{k+1}=
 \begin{cases}
  \cJ w^k,   & k=k_i \quad\text{(full step)},\\[3pt]
  \cJ_i w^k, & k_i<k<k_{i+1} \quad\text{(sieved step)}.
 \end{cases}
 \label{eq:sieved-hpr-output}
\end{equation}
The full output $\bar w_{\mathrm{full}}^{k+1}:=\cJ w^k$ is computed
only at full steps.

\Needspace{13\baselineskip}
\begin{proposition}[Agreement and sieving error]
\label{prop:full-step-agreement}\label{cor:lp-agreement}
Consider a nonterminal block $i$ of Algorithm~\ref{alg:target-progress}.
For any index sets satisfying~\eqref{eq:sieving-selection},
the boxes in~\eqref{eq:sieved-boxes} have the following properties.

\smallskip\noindent\textup{(i) Agreement at the full step.}
We have
\begin{equation}
 \cJ_i w^{k_i}=\cJ w^{k_i}=\bar w^{k_i+1}.
 \label{eq:full-step-agreement}
\end{equation}
\noindent\textup{(ii) Sieving error bound.}
At every sieved step, we have
\begin{equation}
 \nm{\bar w^{k+1}-\bar w_{\mathrm{full}}^{k+1}}
 \le\nm{w^k-w^{k_i}},\qquad k_i<k<k_{i+1}.
 \label{eq:sieving-error-displacement}
\end{equation}
\end{proposition}
\begin{proof}
\hypertarget{proof-lp-agreement}{}%
Write $(\bar y,\bar z,\bar x)=\bar w^{k_i+1}$. By~\eqref{eq:hpr-dppm},
the full step gives
\[
 \cM(w^{k_i}-\bar w^{k_i+1})\in\cT(\bar w^{k_i+1}).
\]
Since $\bar y_{I^i}=0$, the objective $\inner{-\bar y}{s}$
is independent of the coordinates in $I^i$. Removing the
bounds on these coordinates therefore preserves every maximizer
over $K$. Moreover, the second block row of $\cM$ is zero, so
$\bar x$ maximizes $\inner{-\bar z}{x}$ over $C$. Since
$\bar x\in C_i\subseteq C$, it also maximizes this objective
over $C_i$. The third component of the KKT operator is unchanged.
It follows from~\eqref{eq:T} that
\[
 \cM(w^{k_i}-\bar w^{k_i+1})\in\cT_{K_i,C_i}(\bar w^{k_i+1}).
\]
The two HPR subproblems remain strongly convex, so $\cJ_i$ is
single-valued and everywhere defined. Applying
Proposition~\ref{prop:dppm-agreement} with
$\mathcal S_i=\cT_{K_i,C_i}$ proves~\eqref{eq:full-step-agreement}
and~\eqref{eq:sieving-error-displacement}.
\end{proof}

Thus $\bar w^{k+1}=\cJ_i w^k$ throughout block $i$, including
the full step at $k_i$. Both~\eqref{eq:full-step-agreement}
and~\eqref{eq:sieving-error-displacement} hold even when the
reduced LP is infeasible.

\subsection{Selecting the number of sieved steps}
\label{subsec:sieved-steps}

Suppose that Assumption~\ref{ass:kkt} holds and fix
$\gamma\in(0,1]$. Our goal is to select $h_i$ in each
nonterminal block $i$ so as to preserve the full residual bound
\begin{equation}
 \nm{w^k-\bar w_{\mathrm{full}}^{k+1}}
 \le \frac{\operatorname{dist}_{\cM}(w^0,\cT^{-1}(0))}{1+\gamma k},
 \qquad k=k_i+1+s,\quad s=0,\ldots,h_i.
 \label{eq:target-residual-bound}
\end{equation}
Here $s$ counts the sieved steps completed since the full step
at $k_i$. Thus $s=0$ corresponds to the iterate immediately
after the full step, and $s=h_i$ corresponds to the input
$w^{k_{i+1}}$ to the next full step. At $k=0$, the same bound
follows from~\eqref{eq:hpr-step-bound}.

At a sieved step, we do not compute $\bar w_{\mathrm{full}}^{k+1}$,
and the distance from $w^0$ to the KKT solution set is generally
unknown. We use two bounds available at the full step to select
$h_i$.

First, let $e_i:=w^{k_i}-\bar w^{k_i+1}$. Since block $i$ is
nonterminal, $\nm{e_i}>0$. Starting from $D_{-1}=0$, we set
\begin{equation}
 D_i=\max\left\{D_{i-1},\,
 \frac{\max\{0,\ip{e_i}{w^0-\bar w^{k_i+1}}\}^2}{\nm{e_i}^2}
 \right\}.
 \label{eq:target-scale-update}
\end{equation}
Then $\sqrt{D_i}$ is a lower bound on
$\operatorname{dist}_{\cM}(w^0,\cT^{-1}(0))$.
Second, after the full step and $s$ sieved steps, the
displacement from $w^{k_i}$ satisfies
\begin{equation}
 \nm{w^{k_i+1+s}-w^{k_i}}\le r_i(s)
 :=\frac{s+1}{k_i+s+2}
 \left[(k_i+2)\nm{w^{k_i+1}-w^{k_i}}+s\nm{e_i}\right],
 \label{eq:target-motion}
\end{equation}
for $s=0,\ldots,h_i$. The $s$th sieved step takes $w^{k_i+s}$
as input. Hence~\eqref{eq:sieving-error-displacement} bounds the
error at this step by $r_i(s-1)$ for $1\le s\le h_i$.

Appendix~\ref{app:potential} derives both bounds, which can
be computed using only information available at the full step
$k_i$. The following lemma shows that, for any proposed $h_i>0$,
a single inequality involving $r_i(h_i)$ and $\sqrt{D_i}$
suffices to preserve the full residual bound
\eqref{eq:target-residual-bound} throughout the block.

\Needspace{12\baselineskip}
\begin{lemma}[Sufficient condition for the full residual bound]
\label{lem:sieved-step-count}
Suppose that Assumption~\ref{ass:kkt} holds. Consider the updates
of Algorithm~\ref{alg:target-progress}, allowing an arbitrary
number of sieved steps in each nonterminal block $i$.
Let $D_i$ be given by~\eqref{eq:target-scale-update}.
If, in each such block, $h_i$ is either zero or a positive
integer $s$ satisfying
\begin{equation}
 r_i(s)\le\frac{\sqrt{(1-\gamma)D_i}}{1+\gamma(k_i+1+s)},
 \label{eq:target-horizon}
\end{equation}
then~\eqref{eq:target-residual-bound} holds for $s=0,\ldots,h_i$ in every
such block.
\end{lemma}
\begin{proof}
By~\eqref{eq:hpr-dppm}, HPR uses the Halpern
update~\eqref{eq:dppa-halpern}. Proposition~\ref{prop:full-step-agreement}
ensures that $\cJ_i$ satisfies the agreement
condition~\eqref{eq:dppa-agreement}. The result follows from
Lemma~\ref{lem:dppm-step-count} with $Z=\cT^{-1}(0)$.
\end{proof}

The test~\eqref{eq:target-horizon} is independent of the choice
of admissible index sets in~\eqref{eq:sieving-selection}.
We can therefore select $h_i$ before constructing $K_i$ and $C_i$.
We choose the largest count certified by
Lemma~\ref{lem:sieved-step-count}, namely,
\begin{equation}
 h_i=\max\bigl(\{0\}\cup
 \{s\in\mathbb N_+:\text{\eqref{eq:target-horizon} holds}\}\bigr).
 \label{eq:sieved-step-count}
\end{equation}
Since $\nm{e_i}>0$, $r_i(s)$ increases to infinity with $s$,
whereas the right-hand side of~\eqref{eq:target-horizon} is
nonincreasing. Thus, if the test holds at $s=h_i>0$, it holds
for every $s=1,\ldots,h_i$. If it fails at $s=1$, then $h_i=0$.
Algorithm~\ref{alg:choose-step-count} determines $h_i$ by doubling
and bisection in $O(\log(h_i+2))$ scalar tests.

At a given full step, decreasing $\gamma$ relaxes
\eqref{eq:target-horizon} and may allow more sieved steps,
but increases the bound in~\eqref{eq:target-residual-bound}.
When $\gamma=1$, the test fails at $s=1$ since $r_i(1)>0$.
Thus $h_i=0$ in every block, and we recover standard HPR.

\begin{algorithm}[H]
\caption{\textsc{SelectStepCount}}
\label{alg:choose-step-count}
\begin{algorithmic}[1]
\Require $k_i,w^0,w^{k_i},w^{k_i+1},\bar w^{k_i+1},D_{i-1},\gamma$.
\Ensure Number $h_i$ of sieved steps and updated lower bound $D_i$ on
  $\operatorname{dist}_{\cM}^2(w^0,\cT^{-1}(0))$.
\State $e_i\gets w^{k_i}-\bar w^{k_i+1}$.
\State Compute $\nm{e_i}$ and $\nm{w^{k_i+1}-w^{k_i}}$.
\State Update $D_i$ by~\eqref{eq:target-scale-update}.
\State $(h_-,h_+)\gets(0,1)$.
\While{\eqref{eq:target-horizon} holds for $s=h_+$}
  \State $(h_-,h_+)\gets(h_+,2h_+)$.
\EndWhile
\While{$h_+-h_->1$}
  \State $s\gets\lfloor(h_-+h_+)/2\rfloor$.
  \If{\eqref{eq:target-horizon} holds for $s$}
    \State $h_-\gets s$.
  \Else
    \State $h_+\gets s$.
  \EndIf
\EndWhile
\State \Return $(h_-,D_i)$.
\end{algorithmic}
\end{algorithm}

\subsection{Residual bounds and convergence}
\label{subsec:complexity-convergence}

At a sieved step, the computed output $\bar w^{k+1}$ satisfies
the resolvent inclusion for the reduced LP. The following
theorem establishes nonergodic $O(1/k)$ bounds on the KKT
residuals of both the full and computed outputs for the
original LP. Here $k$ counts both full and sieved steps.

\Needspace{17\baselineskip}
\begin{theorem}[KKT residuals and convergence of HPR with sieving]
\label{thm:target-lp}
Suppose that Assumption~\ref{ass:kkt} holds. Let
$\{(w^k,\bar w^{k+1})\}$ be the sequence generated by
Algorithm~\ref{alg:target-progress} with fixed $w^0\in\mathbb W$,
$\sigma>0$, $\cT_1$, and $\gamma\in(0,1]$.
Then, for every iteration $k$, we have
\begin{subequations}\label{eq:sieved-lp-rates}
\begin{align}
 \nm{w^k-\bar w_{\mathrm{full}}^{k+1}}
 &\le \frac{\operatorname{dist}_{\cM}(w^0,\cT^{-1}(0))}{1+\gamma k},
 \notag\\
 \norm{\cR(\bar w_{\mathrm{full}}^{k+1})}
 &\le \sqrt{\norm{\cM}}\,
       \frac{\operatorname{dist}_{\cM}(w^0,\cT^{-1}(0))}{1+\gamma k},
 \label{eq:target-lp-kkt}\\
 \norm{\cR(\bar w^{k+1})}
 &\le \sqrt{\norm{\cM}}\bigl(1+\sqrt{2(1-\gamma)}\bigr)
       \frac{\operatorname{dist}_{\cM}(w^0,\cT^{-1}(0))}{1+\gamma k}.
 \label{eq:computed-lp-kkt}
\end{align}
\end{subequations}
If the algorithm terminates at iteration $k$, then
$\bar w^{k+1}$ is a KKT point of the original LP.
Otherwise, there exists $w^*\in\cT^{-1}(0)$ such that
\[
 \bar w^{k+1}\to w^*,\qquad
 \bar w_{\mathrm{full}}^{k+1}\to w^*,\qquad
 \nm{w^k-w^*}\to0.
\]
\end{theorem}

The \hyperlink{proof-sieved-lp}{proof in Appendix~\ref*{app:lp-sieving}}
applies Theorem~\ref{thm:sieved-dppa} to HPR. The key estimate
for a sieved step $k_i<k<k_{i+1}$ is
\[
 \norm{\cR(\bar w^{k+1})}
 \le \sqrt{\norm{\cM}}\,\nm{w^k-\bar w_{\mathrm{full}}^{k+1}}
      +\sqrt{2\norm{\cM}}\,\nm{w^k-w^{k_i}}.
\]
Applying~\eqref{eq:target-residual-bound} to the first term
gives the standard HPR bound~\eqref{eq:hpr-residual-bound} with
$k+1$ replaced by $1+\gamma k$. The second term accounts for
the fixed variables and removed constraints.
By~\eqref{eq:target-motion} and~\eqref{eq:target-horizon}, it is at
most $\sqrt{2(1-\gamma)}$ times the right-hand side
of~\eqref{eq:target-lp-kkt}. This explains the factor
$1+\sqrt{2(1-\gamma)}$ in~\eqref{eq:computed-lp-kkt}.
Since only finitely many pairs $(K_i,C_i)$ can arise, convergence
follows from Theorem~\ref{thm:target-convergence}.

\section{A practical implementation of HPR-LP with sieving}
\label{sec:implementation}

In this section, we describe our implementation of
Algorithm~\ref{alg:target-progress} in \mbox{HPR-LP}.
Section~\ref{subsec:sieving-selection} presents a practical rule for
selecting the sieved boxes, and Section~\ref{subsec:sieved-iteration-cost}
introduces an efficient procedure for performing the sieved HPR steps.

\Needspace{9\baselineskip}
\begingroup
\subsection{Selecting the sieved boxes in practice}
\label{subsec:sieving-selection}

Since Algorithm~\ref{alg:choose-step-count} determines \(h_i\)
independently of the choice of index sets in~\eqref{eq:sieving-selection},
we can select these sets based on computational considerations.
Reducing the number of nonzeros lowers the arithmetic cost of
the two matrix--vector products at each sieved step.
However, rebuilding the reduced matrix whenever the index sets
change may offset these savings.
This trade-off motivates the following practical selection rule.

\smallskip
\noindent\textbf{Activation of sieving.}
Consider a block \(i\) with \(h_i>0\).
By~\eqref{eq:sieving-selection}, the constraints eligible for removal
and the variables eligible for fixing at their lower or upper bounds
are indexed by
\begin{equation}
\label{eq:sieving-eligible}
\begin{aligned}
 \widetilde I^i
    &:= \{j\in[m]:\bar y_j^{k_i+1}=0\},\\
 \widetilde J_l^i
    &:= \{j\in[n]:\bar x_j^{k_i+1}=(l_v)_j\},\\
 \widetilde J_u^i
    &:= \{j\in[n]:\bar x_j^{k_i+1}=(u_v)_j\}.
\end{aligned}
\end{equation}
Let \(\widetilde J^i:=\widetilde J_l^i\cup\widetilde J_u^i\).
Our current implementation considers constraint removal and
variable fixing separately, so that \(I^i=\varnothing\) or
\(J^i=\varnothing\).
We thus consider two candidate matrices, one obtained by removing
all eligible constraints and the other by fixing all eligible
variables. Their respective nonzero counts are
\[
 N_{\mathrm{row}}^i:=\operatorname{nnz}(A_{[m]\setminus\widetilde I^i,:})
 \quad\text{and}\quad
 N_{\mathrm{col}}^i:=\operatorname{nnz}(A_{:,[n]\setminus\widetilde J^i}).
\]
We can compute both quantities by summing the nonzero counts of
the retained rows or columns of \(A\), without explicitly forming
either matrix.
Since constructing the reduced matrix incurs additional cost,
we apply sieving only if
\begin{equation}
\label{eq:sieving-activation}
 \min\{N_{\mathrm{row}}^i,N_{\mathrm{col}}^i\}
 \leq 0.3\operatorname{nnz}(A).
\end{equation}
Otherwise, we set \(I^i=J_l^i=J_u^i=\varnothing\) and perform
the subsequent \(h_i\) steps using the original boxes \(K,C\)
and the full matrix \(A\).
We count these steps as full steps in Section~\ref{subsec:numerical-setup}.

\smallskip
\noindent\textbf{Selection and update of the index sets.}
We initialize \(I^{-1}=J_l^{-1}=J_u^{-1}=\varnothing\).
Suppose that~\eqref{eq:sieving-activation} holds.
If the previous index sets are all empty, we select the candidate
matrix with fewer nonzeros, breaking ties in favor of variable fixing.
Specifically, we set
\begin{equation}
\label{eq:sieving-candidate-choice}
(I^i,J_l^i,J_u^i)=
\begin{cases}
 (\widetilde I^i,\varnothing,\varnothing)
    & \text{if }N_{\mathrm{row}}^i<N_{\mathrm{col}}^i,\\[2pt]
 (\varnothing,\widetilde J_l^i,\widetilde J_u^i)
    & \text{otherwise}.
\end{cases}
\end{equation}
Applying~\eqref{eq:sieving-candidate-choice} in every block may
require frequent reconstruction of the reduced matrix.
Thus, when at least one previous index set is nonempty, our
default strategy is to retain all previously selected indices
that remain eligible under~\eqref{eq:sieving-selection}.
Specifically, we restore a previously removed constraint if its
multiplier becomes nonzero and release a previously fixed variable
if it no longer attains the same bound.
The resulting index sets are
\begin{equation}
\label{eq:sieving-intersection}
(\widehat I^i,\widehat J_l^i,\widehat J_u^i)
:=
(I^{i-1}\cap\widetilde I^i,\,
 J_l^{i-1}\cap\widetilde J_l^i,\,
 J_u^{i-1}\cap\widetilde J_u^i).
\end{equation}
If all previously selected indices remain eligible, this update
allows us to reuse the reduced matrix from the preceding block.

\smallskip
\noindent\textbf{Reset of the index sets.}
A potential limitation of the default update~\eqref{eq:sieving-intersection}
is that each updated index set is a subset of its predecessor.
Consequently, the number of nonzeros in the reduced matrix cannot
decrease, even as additional constraints become eligible for removal
or additional variables for fixing.
To maintain the effectiveness of sieving, we \emph{reset} the index
sets according to~\eqref{eq:sieving-candidate-choice} whenever the
resulting matrix contains at most half as many nonzeros as the matrix
obtained from the default update~\eqref{eq:sieving-intersection}.
Specifically, with \(\widehat J^i:=\widehat J_l^i\cup\widehat J_u^i\),
the reset criterion is
\begin{equation}
\label{eq:sieving-reselection}
 \min\{N_{\mathrm{row}}^i,N_{\mathrm{col}}^i\}
 \leq 0.5\operatorname{nnz}
 \bigl(A_{[m]\setminus\widehat I^i,\,[n]\setminus\widehat J^i}\bigr).
\end{equation}
The reset criterion ensures that, whenever sieving is applied,
the reduced matrix contains at most twice as many nonzeros as
the candidate with fewer nonzeros.
Together, \eqref{eq:sieving-activation} and~\eqref{eq:sieving-reselection}
ensure that the reduced matrix contains fewer than \(60\%\)
of the nonzeros in \(A\).

Algorithm~\ref{alg:practical-selectboxes} summarizes the proposed
selection rule.
Although the two thresholds are chosen heuristically, the selected
index sets always satisfy~\eqref{eq:sieving-selection}.
Hence, the theoretical guarantees in Theorem~\ref{thm:target-lp}
remain valid for any choice of these thresholds.

\setlength{\intextsep}{10pt plus 2pt minus 2pt}
\begin{algorithm}[H]
\caption{\textsc{SelectBoxes} (practical implementation)}
\label{alg:practical-selectboxes}
\setlength{\baselineskip}{10.5pt}
\begin{algorithmic}[1]
\Require \(\bar w^{k_i+1}\), \(A\), \(K,C\), and previous index sets
  \((I^{i-1},J_l^{i-1},J_u^{i-1})\).
\Ensure Sieved boxes \(K_i,C_i\) and index sets
  \((I^i,J_l^i,J_u^i)\).
\Statex \textbf{Determine whether to apply sieving}
\State Compute the eligible index sets by~\eqref{eq:sieving-eligible}
  and the counts \(N_{\mathrm{row}}^i,N_{\mathrm{col}}^i\).
\If{\eqref{eq:sieving-activation} fails}
  \State \Return \((K,C,\varnothing,\varnothing,\varnothing)\).
\EndIf
\Statex \textbf{Select or reset the index sets}
\If{\(I^{i-1}=J_l^{i-1}=J_u^{i-1}=\varnothing\)}
  \State Select \((I^i,J_l^i,J_u^i)\)
    by~\eqref{eq:sieving-candidate-choice}.
\Else
  \State Compute \((\widehat I^i,\widehat J_l^i,\widehat J_u^i)\)
    by~\eqref{eq:sieving-intersection}.
  \If{\eqref{eq:sieving-reselection} holds}
    \State Reset \((I^i,J_l^i,J_u^i)\)
      by~\eqref{eq:sieving-candidate-choice}.
  \Else
    \State \((I^i,J_l^i,J_u^i)\gets
      (\widehat I^i,\widehat J_l^i,\widehat J_u^i)\).
  \EndIf
\EndIf
\State Form \(K_i,C_i\) by~\eqref{eq:sieved-boxes}.
\State \Return \((K_i,C_i,I^i,J_l^i,J_u^i)\).
\end{algorithmic}
\end{algorithm}
\endgroup

\Needspace{6\baselineskip}
\subsection{Efficient implementation of sieved HPR steps}
\label{subsec:sieved-iteration-cost}

In this subsection, we present an efficient implementation of
the sieved HPR steps that requires one multiplication by the
reduced matrix and one by its transpose per step.

For general LPs, we follow Chen et al.~\cite{chen2026hprlp} and choose
\[
 \cT_1=\lambda_A\mathrm{I}_m-AA^*,\qquad
 \lambda_A\geq\norm{A}^2,\quad \lambda_A>0.
\]
With this choice, both subproblems in Algorithm~\ref{alg:hpr-base}
admit closed-form solutions.
Fix a block \(i\) with \(h_i>0\). Throughout this subsection,
\(k\) indexes the sieved steps, i.e., \(k_i+1\leq k<k_{i+1}\).
After eliminating \(\bar z^{k+1}\), we can write the sieved HPR
iteration as
\begin{equation}
\label{eq:hpr-projection-update}
\left\{
\begin{aligned}
 p^{k+1} &= A^*y^k,\\
 \bar x^{k+1} &=
   \Pi_{C_i}\bigl(x^k+\sigma(p^{k+1}-c)\bigr),\\
 q^{k+1} &= A(2\bar x^{k+1}-x^k),\\
 \bar y^{k+1} &=
   \frac{1}{\sigma\lambda_A}\Bigl[
   \Pi_{K_i}\bigl(q^{k+1}-\sigma\lambda_A y^k\bigr)
   -\bigl(q^{k+1}-\sigma\lambda_A y^k\bigr)\Bigr],\\
 x^{k+1} &=
   \frac{1}{k+2}x^0+\frac{k+1}{k+2}
   \bigl(2\bar x^{k+1}-x^k\bigr),\\
 y^{k+1} &=
   \frac{1}{k+2}y^0+\frac{k+1}{k+2}
   \bigl(2\bar y^{k+1}-y^k\bigr).
\end{aligned}
\right.
\end{equation}
A direct implementation of~\eqref{eq:hpr-projection-update}
would still require one multiplication by \(A\) and one by \(A^*\)
per sieved step, just as in a full HPR step.

For simplicity, we suppress the superscript \(i\) on the index sets.
By~\eqref{eq:sieving-selection} at the full step
and~\eqref{eq:sieved-boxes} at the sieved steps, we have
\begin{equation}
\label{eq:sieved-fixed-coordinates}
 \bar x_J^k=\bar x_J^{k+1}=\bar x_J^{k_i+1},\qquad
 \bar y_I^k=\bar y_I^{k+1}=0.
\end{equation}
We exploit~\eqref{eq:sieved-fixed-coordinates} to derive efficient
updates for the two groups of coordinates
\((x_{\bar J}^k,y_{\bar I}^k)\) and \((x_J^k,y_I^k)\).

\smallskip
\noindent\textbf{Updates of \(x_{\bar J}^k\) and \(y_{\bar I}^k\).}
Since the projections onto \(C_i\) and \(K_i\) act coordinatewise,
it suffices to compute \(p_{\bar J}^{k+1}\) and \(q_{\bar I}^{k+1}\)
to update \(x_{\bar J}^k\) and \(y_{\bar I}^k\).
A direct evaluation of these subvectors still involves \(y_I^k\)
and \(x_J^k\), respectively, which may change at every step.
The key is to express these subvectors recursively in terms of
the matrix--vector products involving the HPR outputs
\(\bar y^k\) and \(\bar x^{k+1}\).
Indeed, by~\eqref{eq:sieved-fixed-coordinates}, we have
\begin{align*}
 (A^*\bar y^k)_{\bar J}
 &=A_{\bar I,\bar J}^*\bar y_{\bar I}^k,\\
 (A\bar x^{k+1})_{\bar I}
 &=A_{\bar I,\bar J}\bar x_{\bar J}^{k+1}
   +A_{\bar I,J}\bar x_J^{k_i+1}.
\end{align*}
Since \(A_{\bar I,J}\bar x_J^{k_i+1}\) remains constant throughout
the block, these two products can be evaluated using the reduced
matrix \(A_{\bar I,\bar J}\) and its transpose.

Both full and sieved steps use the same Halpern update.
Applying \(A^*\) and \(A\) to the updates for \(y^k\) and \(x^k\),
respectively, and using the definitions of \(p^{k+1}\) and
\(q^{k+1}\), we obtain
\begin{align*}
 (k+1)p^{k+1}
 &=A^*y^0+k(2A^*\bar y^k-p^k),\\
 (k+1)q^{k+1}
 &=2(k+1)A\bar x^{k+1}-Ax^0-kq^k.
\end{align*}
Combining the above identities, we can equivalently write
the updates in~\eqref{eq:hpr-projection-update} on the retained
coordinates as
\begingroup
\medmuskip=3mu
\thickmuskip=4mu
\begin{equation}
\label{eq:reduced-hpr-update}
\left\{
\begin{aligned}
 p_{\bar J}^{k+1}
 &=\frac{1}{k+1}A^*_{:,\bar J}y^0
   +\frac{k}{k+1}
   \bigl(2A_{\bar I,\bar J}^*\bar y_{\bar I}^k-p_{\bar J}^k\bigr),\\[3pt]
 \bar x_{\bar J}^{k+1}
 &=\Pi_{C_{\bar J}}\bigl(x_{\bar J}^k
   +\sigma(p_{\bar J}^{k+1}-c_{\bar J})\bigr),\\[3pt]
 q_{\bar I}^{k+1}
 &=2\bigl(A_{\bar I,\bar J}\bar x_{\bar J}^{k+1}
   +A_{\bar I,J}\bar x_J^{k_i+1}\bigr)
   -\frac{A_{\bar I,:}x^0+kq_{\bar I}^k}{k+1},\\[3pt]
 \bar y_{\bar I}^{k+1}
 &=\frac{1}{\sigma\lambda_A}\Bigl[
   \Pi_{K_{\bar I}}\bigl(q_{\bar I}^{k+1}
   -\sigma\lambda_A y_{\bar I}^k\bigr)
   -\bigl(q_{\bar I}^{k+1}
   -\sigma\lambda_A y_{\bar I}^k\bigr)\Bigr],\\[3pt]
 x_{\bar J}^{k+1}
 &=\frac{1}{k+2}x_{\bar J}^0+\frac{k+1}{k+2}
   \bigl(2\bar x_{\bar J}^{k+1}-x_{\bar J}^k\bigr),\\[3pt]
 y_{\bar I}^{k+1}
 &=\frac{1}{k+2}y_{\bar I}^0+\frac{k+1}{k+2}
   \bigl(2\bar y_{\bar I}^{k+1}-y_{\bar I}^k\bigr).
\end{aligned}
\right.
\end{equation}
\endgroup
Here, \(C_{\bar J}\) and \(K_{\bar I}\) denote the restrictions
of \(C\) and \(K\) to the corresponding coordinates.
The full step provides \(p_{\bar J}^{k_i+1}\) and
\(q_{\bar I}^{k_i+1}\) to initialize the recurrences.
Moreover, \(A^*y^0\) and \(Ax^0\) can be computed once per anchor,
and \(A_{\bar I,J}\bar x_J^{k_i+1}\) once per block.
Consequently, each sieved step requires one multiplication by
\(A_{\bar I,\bar J}\) and one by \(A_{\bar I,\bar J}^*\),
together with vector operations on the retained coordinates.

\Needspace{8\baselineskip}
\smallskip
\noindent\textbf{Updates of \(x_J^k\) and \(y_I^k\).}
Since~\eqref{eq:reduced-hpr-update} requires neither \(x_J^k\)
nor \(y_I^k\), we can skip their updates during the sieved steps
and recover their values directly at the end of the block.
Combining the Halpern updates at iterations \(k-1\) and \(k\)
with~\eqref{eq:sieved-fixed-coordinates} gives
\begin{align}
 (k+2)\bigl(x_J^{k+1}-\bar x_J^{k_i+1}\bigr)
 &=k\bigl(x_J^{k-1}-\bar x_J^{k_i+1}\bigr),
 \label{eq:sieved-x-recurrence}\\[4pt]
 (k+2)y_I^{k+1}
 &=k y_I^{k-1}.
 \label{eq:sieved-y-recurrence}
\end{align}
These two-step recurrences show that the scaled quantities
\((k+1)(x_J^k-\bar x_J^{k_i+1})\) and \((k+1)y_I^k\)
are periodic with period two within the block.
Since \(k_{i+1}=k_i+1+h_i\), we obtain
\begin{equation}
\label{eq:sieved-coordinate-recovery}
\left\{
\begin{aligned}
 x_J^{k_{i+1}}
 &=\bar x_J^{k_i+1}
   +\frac{\ell+1}{k_{i+1}+1}
   \bigl(x_J^\ell-\bar x_J^{k_i+1}\bigr),\\
 y_I^{k_{i+1}}
 &=\frac{\ell+1}{k_{i+1}+1}y_I^\ell,
\end{aligned}
\right.
\end{equation}
where \(\ell=k_i+1\) if \(h_i\) is even and \(\ell=k_i\) if \(h_i\)
is odd.
Thus, the updates~\eqref{eq:reduced-hpr-update}
and~\eqref{eq:sieved-coordinate-recovery} yield the same
\(x^{k_{i+1}}\) and \(y^{k_{i+1}}\) as
Algorithm~\ref{alg:target-progress}.

\Needspace{16\baselineskip}
\smallskip
\noindent\textbf{Operation counts.}
Table~\ref{tab:hpr-step-operations} compares the operation counts
of full and sieved HPR steps.
In each block \(i\) with \(h_i>0\), we perform
\eqref{eq:reduced-hpr-update} at each sieved step and
\eqref{eq:sieved-coordinate-recovery} once at the end of the block.
The latter requires three scalar operations per coordinate in
\(J\) and one per coordinate in \(I\), yielding an amortized
cost of \((3|J|+|I|)/h_i\) operations per sieved step.

\begingroup
\setlength{\intextsep}{6pt plus 2pt minus 2pt}
\begin{table}[H]
\centering\small
\caption{Operation counts per HPR step.}
\label{tab:hpr-step-operations}
\setlength{\tabcolsep}{3pt}
\renewcommand{\arraystretch}{1.2}
\begin{tabular*}{\linewidth}{@{\extracolsep{\fill}}lcc@{}}
\hline
Operation & Full step & Sieved step \\
\hline
\noalign{\vskip 1.5pt}
Matrix--vector products
  & \(4\operatorname{nnz}(A)\)
  & \(4\operatorname{nnz}(A_{\bar I,\bar J})\) \\[2pt]
Recursive updates of \(p^{k+1}\) and \(q^{k+1}\)
  & \(0\)
  & \(5|\bar J|+6|\bar I|\) \\[2pt]
Vector operations for \(\bar x^{k+1}\)
  & \(5n\)
  & \(5|\bar J|\) \\[2pt]
Vector operations for \(\bar y^{k+1}\)
  & \(6m\)
  & \(6|\bar I|\) \\[2pt]
Relaxation and Halpern update
  & \(5(n+m)\)
  & \(5(|\bar J|+|\bar I|)\) \\[2pt]
Recovery of \(x_J^{k_{i+1}}\) and \(y_I^{k_{i+1}}\)
  & \(0\)
  & \((3|J|+|I|)/h_i\) \\[2pt]
\hline
\noalign{\vskip 2pt}
\textbf{Total}
  & \(4\operatorname{nnz}(A)+10n+11m\)
  & \(\begin{gathered}
       4\operatorname{nnz}(A_{\bar I,\bar J})+15|\bar J|+17|\bar I|\\[-1pt]
       {}+(3|J|+|I|)/h_i
     \end{gathered}\) \\[2pt]
\hline
\end{tabular*}
\end{table}
\endgroup

Under the selection rule in Section~\ref{subsec:sieving-selection},
the reduced matrix contains fewer than \(60\%\) of the nonzeros
in \(A\).
Thus, the two matrix--vector products in a sieved step require
more than \(40\%\) fewer arithmetic operations than those in a
full step.
Moreover, the amortized cost of recovering the remaining
coordinates decreases as \(1/h_i\) for fixed \(I\) and \(J\).
Consequently, sieving can substantially reduce the average cost
per HPR step when a large fraction of the rows or columns of
\(A\) are removed for many consecutive steps.

\Needspace{12\baselineskip}
\section{Numerical experiments}
\label{sec:main-global-numerical}

{In this section, we evaluate the computational benefits of
incorporating the proposed sieving technique into}
\mbox{\href{https://github.com/PolyU-IOR/HPR-LP-C}{HPR-LP-C~\texttt{v0.1.3}}}.\footnote{\urlstyle{same}\url{https://github.com/PolyU-IOR/HPR-LP-C}.}
Section~\ref{subsec:numerical-setup} describes the experimental
setup, and Section~\ref{subsec:gamma-sensitivity} examines the effect
of the step-count parameter \(\gamma\) on solver performance.
Sections~\ref{subsec:numerical-network}--\ref{subsec:numerical-oliver}
present the numerical results for network LPs, LP relaxations of
mixed-integer programs, and extremely large-scale LPs, respectively.

\subsection{Experimental setup}
\label{subsec:numerical-setup}

\noindent\textbf{Benchmark datasets.}
\begingroup\emergencystretch=2em
{We evaluate sieving on 49 LP instances from three benchmark
collections. To focus on large-scale LPs, we exclude instances
with fewer than \(1{,}000\) rows and fewer than \(1{,}000\) columns
after preprocessing.
We use all 25 instances in Mittelmann's Large Network-LP
Benchmark.}\footnote{\urlstyle{same}\url{https://plato.asu.edu/ftp/network.html}.}
Following Chen et al.~\cite{chen2026hprlp}, we consider the
18 root-node LP relaxations from \mbox{MIPLIB~2017}~\cite{gleixner2021miplib}
whose original constraint matrices contain more than \(10^7\) nonzeros.
Of these, 17 meet our size requirement and form the MIPLIB Large
test set.
Of the 11 extremely large-scale LPs introduced by
Applegate et al.~\cite{applegate2026pdlp}, two exceed the solver's
limit of \(2^{31}-1\) nonzeros, and two others fail to meet our
size requirement.
The remaining seven form the Extremely Large-Scale Instances
test set.
Appendix~\ref{app:instance-sizes} reports the problem sizes
before and after preprocessing.\par
\endgroup

\noindent\textbf{Solver settings.}
We use GPU-Preprocessor
\href{https://github.com/PolyU-IOR/GPU-Preprocessor/commit/55cdd15a0fcec42a993bc6a29557d7cafcf10765}{\texttt{v0.1.1}}~\cite{chen2026gpupreprocessor}
for folding and presolve.
In all experiments, we adopt the restart strategy, adaptive penalty
parameter update rule, and stopping criteria of
Chen et al.~\cite{chen2026hprlp}.
When sieving is enabled, we apply
Algorithm~\ref{alg:target-progress} within each restart cycle.
We declare an instance solved when the relative primal residual,
relative dual residual, and relative duality gap are all below
\(10^{-6}\).
The time limit is \(60{,}000\) seconds per instance.

\begingroup
\setlength{\emergencystretch}{1em}
\noindent\textbf{Computational environment.}
All experiments were conducted on a machine
equipped with two Intel Xeon Gold 6548Y+ CPUs and a single
NVIDIA~H100 PCIe GPU with 80~GB of memory.
Both implementations were compiled with CUDA~13.3.\par
\endgroup

\noindent\textbf{Performance measures.}
To assess the computational benefits of sieving, we use the solve time reported by HPR-LP-C,
which excludes data input, preprocessing, and workspace setup.
For runs that reach the time limit, we record the limit as the
solve time and the number of completed HPR steps as the iteration
count.
We compute the average time per iteration by dividing the solve
time by the iteration count.
Following Mittelmann's benchmarking practice,\footnote{\urlstyle{same}\url{https://plato.asu.edu/ftp/shgeom.html}.}
we summarize solve times for each test set using the shifted
geometric mean
\[
  \operatorname{SGM}_{10}(t_1,\ldots,t_n)
  =\Big(\prod_{j=1}^n(t_j+10)\Big)^{1/n}-10.
\]
We use the same measure for iteration counts.
We define the overall speedup as the ratio of the
\(\operatorname{SGM}_{10}\) of solve times without sieving to
that with sieving.

\noindent\textbf{Sieving statistics.}
For each run with sieving, we report the mean number of consecutive
sieved steps over all blocks satisfying~\eqref{eq:sieving-activation}.
Let \(A\in\R^{m\times n}\) denote the constraint matrix after
preprocessing and \(A_k\in\R^{m_k\times n_k}\) the matrix used
in the \(k\)-th HPR step.
Let \(N\) and \(N_{\mathrm{full}}\) denote the total number of
HPR steps and the number of full steps, respectively.
We also report the following four percentages computed over
all \(N\) steps, including full steps.
\[
\begin{aligned}
\text{Sieved step ratio (\%)} &=
 100\,\frac{N-N_{\mathrm{full}}}{N},\\
\text{Variables fixed (\%)} &=
 \frac{100}{N}\sum_{k=1}^N\frac{n-n_k}{n},\\
\text{Constraints removed (\%)} &=
 \frac{100}{N}\sum_{k=1}^N\frac{m-m_k}{m},\\
\text{NNZ reduction (\%)} &=
 \frac{100}{N}\sum_{k=1}^N
 \frac{\operatorname{nnz}(A)-\operatorname{nnz}(A_k)}
      {\operatorname{nnz}(A)}.
\end{aligned}
\]

\subsection{Effect of the step-count parameter \texorpdfstring{$\gamma$}{γ}}
\label{subsec:gamma-sensitivity}

As discussed in Section~\ref{subsec:sieved-steps}, decreasing
\(\gamma\) allows more consecutive sieved steps but weakens the
residual bound~\eqref{eq:target-residual-bound}.
To examine this trade-off, we test six values of \(\gamma\) on
the 25 instances in Mittelmann's Large Network-LP Benchmark.

Table~\ref{tab:gamma-sensitivity} shows that as \(\gamma\) decreases
from \(10^{-1}\) to \(10^{-4}\), the median sieved step ratio
increases from \(88.85\%\) to \(99.83\%\), while the
\(\operatorname{SGM}_{10}\) of solve times decreases from
106.725 to 19.952 seconds.
A further decrease in \(\gamma\) to \(10^{-6}\) raises the median
sieved step ratio by just 0.05 percentage points but increases
the \(\operatorname{SGM}_{10}\) of iteration counts and solve times
by \(28.6\%\) and \(26.3\%\), respectively.
We therefore use \(\gamma=10^{-4}\) in all subsequent experiments,
as it yields the lowest \(\operatorname{SGM}_{10}\) of solve times
among the six values tested.

\begin{table}[H]
\centering\small
\caption{Effect of \(\gamma\) on the performance of HPR-LP-C
with sieving on the Large Network-LP Benchmark.}
\label{tab:gamma-sensitivity}
\setlength{\tabcolsep}{4pt}
\renewcommand{\arraystretch}{1.1}
\begin{tabular*}{\linewidth}{@{}l@{\extracolsep{\fill}}rrr@{}}
\hline
 & \multicolumn{2}{c}{\(\operatorname{SGM}_{10}\)}
 & \multicolumn{1}{c}{Median} \\
\cline{2-3}\cline{4-4}
\(\gamma\) & Solve time (s) & Iterations & Sieved step ratio (\%) \\
\hline
\(10^{-1}\) & 106.725 & 379,748 & 88.85 \\
\(10^{-2}\) & 34.722 & 363,897 & 98.81 \\
\(10^{-3}\) & 24.075 & 398,595 & 99.73 \\
\(10^{-4}\) & \textbf{19.952} & 365,209 & 99.83 \\
\(10^{-5}\) & 21.398 & 412,084 & 99.87 \\
\(10^{-6}\) & 25.191 & 469,572 & 99.88 \\
\hline
\end{tabular*}
\end{table}

\FloatBarrier

\newcommand{\sievingColumnRules}[1]{%
  \noalign{\vskip 1.724pt}%
  \omit &\multispan5\hskip5pt\leaders\hrule height 0.3pt\hfill\hskip5pt
        &\multispan{#1}\hskip5pt\leaders\hrule height 0.3pt\hfill\kern0pt\cr
  \noalign{\vskip 2.8015pt}%
}

\Needspace{14\baselineskip}
\begingroup
\subsection{Mittelmann's Large Network-LP Benchmark}
\label{subsec:numerical-network}

The 25 instances in Mittelmann's Large Network-LP Benchmark are
minimum-cost flow problems~\cite{ahuja1993network}.
The structure of these problems is particularly favorable for
sieving.
Indeed, for a network with \(m\) nodes, at most \(m-1\) arc flows
lie strictly between their bounds at any basic optimal solution.
Since the number of arcs far exceeds the number of nodes in
these instances, most arc flows in such a solution are either
zero or at capacity.
When the projected iterates exhibit this structure, sieving can
fix a large fraction of the variables at their bounds.

As shown in Table~\ref{tab:main-global-network}, sieving reduces
the solve time on all 25 instances, achieving speedups exceeding
\(10\times\) on 16 of them.
The \(\operatorname{SGM}_{10}\) of solve times decreases from
143.070 to 19.952 seconds, yielding an overall speedup of
\(\boldsymbol{7.17\times}\), whereas the
\(\operatorname{SGM}_{10}\) of iteration counts decreases by
only \(0.99\%\).

The observed speedups are primarily due to the lower computational
cost per iteration.
Table~\ref{tab:sieving-network} shows that sieving fixes \(95.47\%\) of the variables on average.
Since each column of the node--arc incidence matrix contains
exactly two nonzeros, the number of nonzeros decreases by the
same percentage.
Moreover, the mean sieved step ratio is \(98.94\%\), with an
average of \(691.15\) consecutive sieved steps.
This allows us to amortize the cost of constructing the reduced
matrix and recovering the remaining coordinates over many
iterations.
Consequently, the mean time per iteration across the 25 instances
decreases from \(306.97\) to \(32.56\,\mu\mathrm{s}\).

\begingroup
\clearpage
\setlength{\intextsep}{6pt plus 2pt minus 2pt}
\begin{table}[H]
\centering\small
\caption{Solve times, iteration counts, and speedups on the Large Network-LP Benchmark.}
\label{tab:main-global-network}
\setlength{\tabcolsep}{2pt}
\renewcommand{\arraystretch}{0.93}
\begin{tabular*}{\linewidth}{@{}l@{\hspace{8pt}\extracolsep{\fill}}rrrrr@{}}
\hline\noalign{\vskip 1.5pt}
 & \multicolumn{2}{c}{No sieving} & \multicolumn{2}{c}{With sieving} & \\
\cline{2-3}\cline{4-5}\noalign{\vskip 1.5pt}
Instance & Iterations & Time (s) & Iterations & Time (s) & Speedup ($\times$) \\
\hline\noalign{\vskip 1pt}
16\_n14 & 937,050 & 18.804 & 1,343,867 & 12.202 & 1.54 \\
goto14\_256\_1 & 674,850 & 134.293 & 767,525 & 8.837 & \textbf{15.20} \\
goto14\_256\_2 & 829,050 & 164.613 & 635,161 & 8.544 & \textbf{19.27} \\
goto14\_256\_3 & 3,787,350 & 750.879 & 3,149,816 & 41.023 & \textbf{18.30} \\
goto14\_256\_4 & 471,900 & 93.938 & 546,421 & 7.107 & \textbf{13.22} \\
goto14\_256\_5 & 675,900 & 134.349 & 694,443 & 8.630 & \textbf{15.57} \\
goto16\_64\_1 & 2,208,150 & 488.094 & 2,320,002 & 38.010 & \textbf{12.84} \\
goto16\_64\_2 & 2,875,200 & 635.011 & 2,660,882 & 44.347 & \textbf{14.32} \\
goto16\_64\_3 & 2,166,750 & 479.032 & 2,893,655 & 44.702 & \textbf{10.72} \\
goto16\_64\_4 & 2,608,200 & 575.976 & 3,046,293 & 46.226 & \textbf{12.46} \\
goto16\_64\_5 & 1,918,950 & 423.877 & 1,981,178 & 32.471 & \textbf{13.05} \\
goto32\_512\_1 & 4,241,100 & 3,226.919 & 2,296,126 & 111.395 & \textbf{28.97} \\
goto32\_512\_2 & 3,884,550 & 2,953.153 & 2,483,124 & 105.674 & \textbf{27.95} \\
goto32\_512\_3 & 4,266,450 & 3,252.530 & 4,608,134 & 185.876 & \textbf{17.50} \\
goto32\_512\_4 & 3,203,250 & 2,438.020 & 3,913,872 & 135.181 & \textbf{18.04} \\
goto32\_512\_5 & 4,613,700 & 3,503.123 & 3,568,577 & 147.747 & \textbf{23.71} \\
i\_n13 & 401,850 & 21.416 & 391,014 & 5.310 & 4.03 \\
lo10 & 19,050 & 0.735 & 16,889 & 0.458 & 1.60 \\
long15 & 6,000 & 0.541 & 6,800 & 0.344 & 1.57 \\
netlarge1 & 11,550 & 5.397 & 11,629 & 1.047 & 5.16 \\
netlarge2 & 11,000 & 1.236 & 13,000 & 0.780 & 1.58 \\
netlarge3 & 29,550 & 6.788 & 32,000 & 1.121 & 6.05 \\
netlarge6 & 53,250 & 31.162 & 37,501 & 2.797 & \textbf{11.14} \\
square15 & 5,900 & 0.503 & 6,700 & 0.327 & 1.54 \\
wide15 & 6,000 & 0.541 & 6,800 & 0.370 & 1.46 \\
\hline
\textbf{SGM10} & \textbf{368,848} & \textbf{143.070} & \textbf{365,209} & \textbf{19.952} & \textbf{\textemdash} \\
\hline
\end{tabular*}
\end{table}

\begin{table}[H]
\centering\small
\caption{Sieving statistics and average time per iteration on the 25 network instances.}
\label{tab:sieving-network}
\setlength{\tabcolsep}{2.10pt}
\renewcommand{\arraystretch}{0.93}
\resizebox{\linewidth}{!}{%
\begin{tabular}{@{}l@{\hspace{6pt}}rrrrrrr@{}}
\hline\noalign{\vskip 1.5pt}
 & \multicolumn{5}{c}{Sieving statistics} & \multicolumn{2}{c}{Time per iteration} \\
\sievingColumnRules{2}
 & Consecutive & Sieved & Variables & Constraints & NNZ & No & With \\
Instance & sieved steps & step ratio & fixed & removed & reduction & sieving & sieving \\
 & (mean) & (\%) & (\%) & (\%) & (\%) & ($\mu$s) & ($\mu$s) \\
\hline\noalign{\vskip 1pt}
16\_n14 & 161.48 & 99.14 & 88.79 & 0.00 & 88.79 & 20.07 & 9.08 \\
goto14\_256\_1 & 757.42 & 99.87 & 98.62 & 0.00 & 98.62 & 199.00 & 11.51 \\
goto14\_256\_2 & 586.02 & 99.83 & 98.27 & 0.00 & 98.27 & 198.56 & 13.45 \\
goto14\_256\_3 & 432.20 & 99.77 & 98.18 & 0.00 & 98.18 & 198.26 & 13.02 \\
goto14\_256\_4 & 586.55 & 99.83 & 98.33 & 0.00 & 98.33 & 199.06 & 13.01 \\
goto14\_256\_5 & 644.99 & 99.85 & 98.37 & 0.00 & 98.37 & 198.77 & 12.43 \\
goto16\_64\_1 & 944.40 & 99.89 & 95.66 & 0.00 & 95.66 & 221.04 & 16.38 \\
goto16\_64\_2 & 749.60 & 99.87 & 95.78 & 0.00 & 95.78 & 220.86 & 16.67 \\
goto16\_64\_3 & 1,433.63 & 99.93 & 95.89 & 0.00 & 95.89 & 221.08 & 15.45 \\
goto16\_64\_4 & 1,490.09 & 99.93 & 95.78 & 0.00 & 95.78 & 220.83 & 15.17 \\
goto16\_64\_5 & 1,121.48 & 99.91 & 95.38 & 0.00 & 95.38 & 220.89 & 16.39 \\
goto32\_512\_1 & 1,253.03 & 99.92 & 96.98 & 0.00 & 96.98 & 760.87 & 48.51 \\
goto32\_512\_2 & 1,184.26 & 99.92 & 97.22 & 0.00 & 97.22 & 760.23 & 42.56 \\
goto32\_512\_3 & 1,785.10 & 99.94 & 97.20 & 0.00 & 97.20 & 762.35 & 40.34 \\
goto32\_512\_4 & 1,868.98 & 99.95 & 97.47 & 0.00 & 97.47 & 761.11 & 34.54 \\
goto32\_512\_5 & 1,606.47 & 99.94 & 97.32 & 0.00 & 97.32 & 759.29 & 41.40 \\
i\_n13 & 346.57 & 99.71 & 96.79 & 0.00 & 96.79 & 53.29 & 13.58 \\
lo10 & 36.70 & 97.34 & 81.33 & 0.00 & 81.33 & 38.56 & 27.14 \\
long15 & 21.89 & 95.62 & 91.59 & 0.00 & 91.59 & 90.13 & 50.56 \\
netlarge1 & 36.03 & 97.29 & 96.99 & 0.00 & 96.99 & 467.23 & 90.00 \\
netlarge2 & 37.01 & 97.36 & 95.03 & 0.00 & 95.03 & 112.36 & 59.99 \\
netlarge3 & 80.22 & 98.77 & 98.27 & 0.00 & 98.27 & 229.70 & 35.04 \\
netlarge6 & 70.84 & 98.61 & 98.55 & 0.00 & 98.55 & 585.20 & 74.57 \\
square15 & 21.79 & 95.60 & 91.45 & 0.00 & 91.45 & 85.33 & 48.76 \\
wide15 & 21.89 & 95.62 & 91.59 & 0.00 & 91.59 & 90.21 & 54.48 \\
\hline
\textbf{Mean} & \textbf{691.15} & \textbf{98.94} & \textbf{95.47} & \textbf{0.00} & \textbf{95.47} & \textbf{306.97} & \textbf{32.56} \\
\hline
\end{tabular}}
\end{table}

\FloatBarrier
\endgroup

\subsection{MIP relaxations}
\label{subsec:numerical-miplib}

The 17 instances in MIPLIB Large are root-node LP relaxations
of mixed-integer programs from \mbox{MIPLIB~2017}~\cite{gleixner2021miplib}.
Their constraint matrices exhibit more diverse sparsity patterns
than those of the network LPs, allowing us to assess the
effectiveness of both variable fixing and constraint removal.

As shown in Table~\ref{tab:main-global-miplib}, HPR-LP-C solves
all 17 instances with sieving and 16 without sieving.
For \mbox{\nolinkurl{neos-4535459-waipa}}, which remains unsolved
without sieving, we use the time limit of \(60{,}000\) seconds
as the solve time.
Across all 17 instances, the \(\operatorname{SGM}_{10}\) of solve
times decreases from 21.022 to 9.318 seconds, yielding an overall
speedup of \(\boldsymbol{2.26\times}\). Among the 16 instances solved by both implementations, sieving reduces the solve time on 13. Across these 16 instances, the overall speedup is \(\boldsymbol{3.54\times}\), despite an \(11.81\%\) increase in the \(\operatorname{SGM}_{10}\) of iteration counts.

As shown in Table~\ref{tab:sieving-miplib}, sieving reduces the
average time per iteration on 14 of the 17 instances.
In particular, sieving fixes \(99.71\%\) of the variables on
\mbox{\nolinkurl{ivu06-big}} and removes \(98.24\%\) of the
constraints on \mbox{\nolinkurl{neos-3208254-reiu}} on average.
The corresponding speedups per iteration are \(22.95\times\) and
\(3.88\times\), respectively.
On the remaining three instances, sieving increases both the
average time per iteration and the solve time.
The \(60.86\%\) reduction in nonzeros on \mbox{\nolinkurl{dlr1}}
is the smallest in the test set and may be insufficient to offset
the cost of the additional vector operations.
Although the reduction exceeds \(80\%\) on each of the other two
instances, the mean number of consecutive sieved steps is only
\(5.95\) on \mbox{\nolinkurl{neos-2991472-kalu}} and \(7.14\) on
\mbox{\nolinkurl{neos-3740487-motru}}.
These short blocks leave few steps over which to amortize the
cost of matrix construction and coordinate recovery.

\setlength{\intextsep}{4pt plus 1pt minus 2pt}
\begin{table}[H]
\centering\small
\caption{Solve times, iteration counts, and speedups on MIPLIB Large.}
\label{tab:main-global-miplib}
\setlength{\tabcolsep}{2pt}
\renewcommand{\arraystretch}{0.93}
\begin{tabular*}{\linewidth}{@{}l@{\hspace{8pt}\extracolsep{\fill}}rrrrr@{}}
\hline\noalign{\vskip 1.5pt}
 & \multicolumn{2}{c}{No sieving} & \multicolumn{2}{c}{With sieving} & \\
\cline{2-3}\cline{4-5}\noalign{\vskip 1.5pt}
Instance & Iterations & Time (s) & Iterations & Time (s) & Speedup ($\times$) \\
\hline\noalign{\vskip 1pt}
dlr1 & 70,950 & 6.708 & 67,950 & 7.641 & 0.88 \\
ivu06-big & 348,150 & 72.661 & 435,560 & 3.960 & \textbf{18.35} \\
ivu59 & 282,600 & 85.689 & 276,118 & 3.480 & \textbf{24.62} \\
kottenpark09 & 7,600 & 0.523 & 7,300 & 0.379 & 1.38 \\
neos-2991472-kalu & 800 & 0.043 & 800 & 0.067 & 0.65 \\
neos-3208254-reiu & 67,800 & 22.125 & 70,915 & 5.961 & 3.71 \\
neos-3740487-motru & 1,100 & 0.096 & 1,100 & 0.212 & 0.45 \\
neos-4332801-seret & 12,300 & 0.296 & 15,960 & 0.295 & 1.00 \\
neos-4332810-sesia & 72,300 & 1.393 & 98,000 & 1.033 & 1.35 \\
neos-4535459-waipa & 25,785,750 & 60,000\(^\dagger\) & 31,025,415 & 17,255.352 & 3.48\(^\dagger\) \\
neos-4545615-waita & 36,300 & 1.018 & 48,495 & 0.976 & 1.04 \\
nucorsav & 2,800 & 1.146 & 2,900 & 0.992 & 1.16 \\
scpn2 & 19,500 & 0.715 & 40,000 & 0.517 & 1.38 \\
square41 & 149,850 & 2.689 & 169,437 & 1.803 & 1.49 \\
square47 & 107,250 & 2.250 & 103,497 & 1.220 & 1.84 \\
t11nonreg & 1,109,400 & 284.550 & 1,046,235 & 24.849 & \textbf{11.45} \\
usafa & 19,500 & 1.880 & 19,252 & 1.190 & 1.58 \\
\hline
\textbf{SGM10} & \textbf{48,847} & \textbf{21.022} & \textbf{54,851} & \textbf{9.318} & \textbf{\textemdash} \\
\hline
\end{tabular*}
\par\smallskip\raggedright\footnotesize
\(\dagger\) The speedup uses the time limit for the unsolved run without sieving.
\end{table}

\begin{table}[H]
\centering\small
\caption{Sieving statistics and average time per iteration on MIPLIB Large.}
\label{tab:sieving-miplib}
\setlength{\tabcolsep}{2.10pt}
\renewcommand{\arraystretch}{0.93}
\resizebox{\linewidth}{!}{%
\begin{tabular}{@{}l@{\hspace{6pt}}rrrrrrrr@{}}
\hline\noalign{\vskip 1.5pt}
 & \multicolumn{5}{c}{Sieving statistics} & \multicolumn{3}{c}{Time per iteration} \\
\sievingColumnRules{3}
 & Consecutive & Sieved & Variables & Constraints & NNZ & No & With & \\
Instance & sieved steps & step ratio & fixed & removed & reduction & sieving & sieving & Speedup \\
 & (mean) & (\%) & (\%) & (\%) & (\%) & ($\mu$s) & ($\mu$s) & ($\times$) \\
\hline\noalign{\vskip 1pt}
dlr1 & 140.76 & 97.36 & 58.30 & 0.00 & 60.86 & 94.54 & 112.45 & 0.84 \\
ivu06-big & 614.07 & 99.82 & 99.71 & 0.00 & 99.70 & 208.71 & 9.09 & 22.95 \\
ivu59 & 446.40 & 99.75 & 99.64 & 0.00 & 99.62 & 303.21 & 12.60 & 24.06 \\
kottenpark09 & 25.20 & 95.29 & 83.78 & 0.00 & 74.22 & 68.87 & 51.90 & 1.33 \\
neos-2991472-kalu & 5.95 & 85.50 & 0.00 & 82.94 & 84.64 & 53.98 & 83.16 & 0.65 \\
neos-3208254-reiu & 130.32 & 99.24 & 0.00 & 98.24 & 98.24 & 326.33 & 84.05 & 3.88 \\
neos-3740487-motru & 7.14 & 87.64 & 0.00 & 87.64 & 83.25 & 87.27 & 192.27 & 0.45 \\
neos-4332801-seret & 41.11 & 97.62 & 0.00 & 82.00 & 80.05 & 24.07 & 18.46 & 1.30 \\
neos-4332810-sesia & 145.49 & 99.32 & 0.00 & 83.43 & 82.43 & 19.27 & 10.54 & 1.83 \\
neos-4535459-waipa & 5,546.89 & 98.31 & 71.59 & 0.00 & 78.82 & 2,326.87 & 556.17 & 4.18 \\
neos-4545615-waita & 107.49 & 99.08 & 90.10 & 0.07 & 87.37 & 28.05 & 20.13 & 1.39 \\
nucorsav & 13.14 & 92.90 & 0.00 & 92.90 & 91.97 & 409.20 & 341.94 & 1.20 \\
scpn2 & 93.29 & 98.89 & 93.23 & 0.00 & 92.94 & 36.66 & 12.92 & 2.84 \\
square41 & 262.92 & 99.62 & 96.08 & 0.00 & 96.45 & 17.95 & 10.64 & 1.69 \\
square47 & 189.95 & 99.48 & 96.30 & 0.00 & 96.53 & 20.98 & 11.79 & 1.78 \\
t11nonreg & 188.81 & 99.47 & 98.24 & 0.00 & 98.61 & 256.49 & 23.75 & 10.80 \\
usafa & 52.23 & 97.13 & 0.01 & 78.66 & 75.76 & 96.40 & 61.82 & 1.56 \\
\hline
\end{tabular}}
\end{table}

\FloatBarrier
\endgroup

\Needspace{16\baselineskip}
\subsection{Extremely large-scale LP instances}
\label{subsec:numerical-oliver}

\begingroup
We consider the seven extremely large-scale LP instances from
the collection of Applegate et al.~\cite{applegate2026pdlp}.
After preprocessing, the number of nonzeros in their constraint
matrices ranges from 18.7 million to 688.7 million
(Table~\ref{tab:sizes-hinder}).
For the largest of these matrices, the two matrix--vector
products in a single full HPR step process approximately
1.38 billion nonzeros.
At this scale, reducing the number of nonzeros can lead to
substantial computational savings.

As shown in Table~\ref{tab:main-global-oliver}, sieving reduces
the solve time on six of the seven instances.
The \(\operatorname{SGM}_{10}\) of solve times decreases from
2,174.212 to 430.516 seconds, yielding an overall speedup of
\(\boldsymbol{5.05\times}\), despite a \(15.99\%\) increase in
the \(\operatorname{SGM}_{10}\) of iteration counts.
On \(\mathtt{supply\text{-}chain}\), sieving reduces the solve time from over three hours to less than six minutes, yielding the largest speedup of \(\boldsymbol{30.53\times}\).

\setlength{\intextsep}{4pt plus 1pt minus 2pt}
\begin{table}[H]
\centering\small
\caption{Solve times, iteration counts, and speedups on
the Extremely Large-Scale Instances test set.}
\label{tab:main-global-oliver}
\setlength{\tabcolsep}{2pt}
\renewcommand{\arraystretch}{1.04}
\begin{tabular*}{\linewidth}{@{}l@{\hspace{8pt}\extracolsep{\fill}}rrrrr@{}}
\hline\noalign{\vskip 1.5pt}
 & \multicolumn{2}{c}{No sieving} & \multicolumn{2}{c}{With sieving} & \\
\cline{2-3}\cline{4-5}\noalign{\vskip 1.5pt}
Instance & Iterations & Time (s) & Iterations & Time (s) & Speedup ($\times$) \\
\hline\noalign{\vskip 1pt}
mediterranean-shipping & 599,700 & 7,544.506 & 1,119,655 & 861.757 & 8.75 \\
production-inventory & 154,950 & 294.532 & 154,950 & 309.049 & 0.95 \\
qap-tho-150 & 158,400 & 971.633 & 150,254 & 485.029 & 2.00 \\
qap-wil-100 & 130,800 & 56.719 & 139,495 & 16.006 & 3.54 \\
supply-chain & 501,150 & 10,900.284 & 576,815 & 357.003 & \textbf{30.53} \\
tsp-gaia-10m & 57,300 & 2,768.145 & 59,000 & 417.238 & 6.63 \\
world-shipping & 4,021,950 & 51,922.119 & 5,075,415 & 5,723.723 & 9.07 \\
\hline
\textbf{SGM10} & \textbf{300,719} & \textbf{2,174.212} & \textbf{348,808} & \textbf{430.516} & \textbf{\textemdash} \\
\hline
\end{tabular*}
\end{table}

\Needspace{16\baselineskip}
Table~\ref{tab:sieving-oliver} shows that, on each of these
six instances, the sieved step ratio exceeds \(98\%\).
Variable fixing reduces the number of nonzeros by
\(65.50\%\) to \(99.31\%\) on average, yielding speedups per
iteration ranging from \(1.90\times\) to \(35.14\times\).
In particular, on \mbox{\nolinkurl{supply-chain}}, sieving
fixes \(98.70\%\) of the variables and reduces the number of
nonzeros by \(98.65\%\) on average, yielding a
\(35.14\times\) speedup per iteration.
On \mbox{\nolinkurl{production-inventory}}, the activation
criterion~\eqref{eq:sieving-activation} is never satisfied.
HPR-LP-C therefore performs \(154{,}950\) full steps both
with and without sieving, with a \(4.93\%\) increase in solve
time when sieving is enabled.

\begin{table}[H]
\centering\small
\caption{Sieving statistics and average time per iteration on
the Extremely Large-Scale Instances test set.
A dash indicates that no sieved steps are taken.}
\label{tab:sieving-oliver}
\setlength{\tabcolsep}{2.10pt}
\renewcommand{\arraystretch}{1.06}
\resizebox{\linewidth}{!}{%
\begin{tabular}{@{}l@{\hspace{6pt}}rrrrrrrr@{}}
\hline\noalign{\vskip 1.5pt}
 & \multicolumn{5}{c}{Sieving statistics} & \multicolumn{3}{c}{Time per iteration} \\
\sievingColumnRules{3}
 & Consecutive & Sieved & Variables & Constraints & NNZ & No & With & \\
Instance & sieved steps & step ratio & fixed & removed & reduction & sieving & sieving & Speedup \\
 & (mean) & (\%) & (\%) & (\%) & (\%) & ($\mu$s) & ($\mu$s) & ($\times$) \\
\hline\noalign{\vskip 1pt}
mediterranean-shipping & 772.78 & 99.87 & 99.38 & 0.00 & 99.31 & 12,580.47 & 769.66 & 16.35 \\
production-inventory & \textemdash & 0.00 & 0.00 & 0.00 & 0.00 & 1,900.82 & 1,994.51 & 0.95 \\
qap-tho-150 & 320.48 & 99.18 & 65.95 & 0.00 & 65.50 & 6,134.04 & 3,228.06 & 1.90 \\
qap-wil-100 & 255.15 & 99.50 & 89.44 & 0.00 & 88.39 & 433.63 & 114.74 & 3.78 \\
supply-chain & 492.00 & 99.80 & 98.70 & 0.00 & 98.65 & 21,750.54 & 618.92 & 35.14 \\
tsp-gaia-10m & 98.08 & 98.91 & 91.30 & 0.00 & 91.54 & 48,309.68 & 7,071.83 & 6.83 \\
world-shipping & 1,212.34 & 99.92 & 98.78 & 0.00 & 98.56 & 12,909.69 & 1,127.73 & 11.45 \\
\hline
\end{tabular}}
\end{table}

\FloatBarrier
\endgroup

Across the three test sets, sieving achieves overall speedups ranging from \(\boldsymbol{2.26\times}\) to \(\boldsymbol{7.17\times}\). Among the 48 instances solved by both implementations, sieving reduces the solve time on 44, including 29 for which the iteration count increases. These results indicate that the computational savings arise primarily from the lower cost per iteration. Consistent with the analysis in Section~\ref{subsec:sieved-iteration-cost}, the savings are particularly pronounced when sieving substantially reduces the number of nonzeros and allows many consecutive sieved steps.

\begingroup

\section{Conclusion}
\label{sec:conclusion}

In this paper, we developed a general sieving framework for
HsPPA and established a nonergodic \(O(1/k)\) bound on the
fixed-point residual.
We further established global convergence when the family
of resolvents is finite.
Specializing this framework to HPR-LP, we proved that sieving
preserves convergence and the nonergodic \(O(1/k)\) bound on
the KKT residual of the original LP, even when the reduced
LPs are infeasible or unbounded.
By exploiting the structure of the Halpern updates, we developed
an efficient implementation of the proposed sieving technique.
Numerical experiments on three benchmark collections demonstrated
the effectiveness of sieving in reducing the solve times of
large-scale LPs.
Note that the proposed sieving technique is derived from the
iteration complexity analysis of HsPPA.
An interesting direction for future research is to develop
algorithm-independent sieving techniques with theoretical
convergence guarantees for general constrained optimization
problems.

\endgroup

\section*{Statements and Declarations}

\textbf{Funding} The work of Defeng Sun was supported by the Research Center for Intelligent Operations Research, RGC Senior Research Fellow Scheme No. SRFS2223-5S02, and  GRF Project No. 15307523. The work of Yancheng Yuan was supported by the NSFC Young Scientists Fund (Project No. 12501440), the RGC Early Career Scheme (Project No. 25305424), and the Research Center for Intelligent
Operations Research. The work of Xinyuan Zhao was supported in part by the National Natural Science Foundation of China under Grants 12271015 and 12671351.

~\\
\noindent\textbf{Conflict of interest}   The authors declare that they have no conflict of interest.

~\\
\noindent\textbf{Data Availability} The datasets analyzed during the current study are available from the corresponding author on reasonable request.

\providecommand{\doi}[1]{\url{https://doi.org/#1}}
\providecommand{\urlprefix}{}

\clearpage
\appendix
\normalsize

\section{Analysis of HsPPA with sieving}
\label{app:sieved-dppa}
We develop a sieving strategy for HsPPA that retains the
$O(1/k)$ convergence rate of the full residual for the original
inclusion, where $k$ counts both full and sieved steps. We also
establish convergence when the family of resolvents is finite.

Consider the monotone inclusion
\begin{equation}
 \text{find } w\in\mathcal H \quad\text{such that}\quad 0\in\cT(w),
 \label{eq:dppm-problem}
\end{equation}
where $\mathcal H$ is a finite-dimensional real Hilbert space and
$\cT:\mathcal H\rightrightarrows\mathcal H$ is maximal monotone.
For the complexity and convergence analysis, we assume that
\begin{equation}
 Z:=\cT^{-1}(0)=\{w\in\mathcal H:0\in\cT(w)\}\ne\varnothing.
 \label{eq:dppm-solvability}
\end{equation}
Let $\cM:\mathcal H\to\mathcal H$ be a self-adjoint, positive
semidefinite linear operator such that the resolvent
$\cJ:=(\cM+\cT)^{-1}\cM$ is single-valued and everywhere defined.
For $u,v\in\mathcal H$, we define the bilinear form and the
associated seminorm by
\[
 \ip{u}{v}:=\inner{\cM u}{v},\qquad \nm{u}:=\sqrt{\ip{u}{u}}.
\]
Throughout this appendix, we denote the distance from the anchor
$w^0\in\mathcal H$ to $Z$ in the $\cM$-seminorm by
\[
 d:=\operatorname{dist}_{\cM}(w^0,Z)=\inf_{z\in Z}\nm{w^0-z}.
\]

Starting from $w^0$, HsPPA~\cite{sun2025dppm} computes, for $k\ge0$,
\begin{subequations}\label{eq:dppm-baseline}
\begin{align}
 \bar w^{k+1}&=\cJ w^k, \label{eq:dppm-output}\\
 \widehat w^{k+1}&=2\bar w^{k+1}-w^k,\qquad
 w^{k+1}=\frac{w^0+(k+1)\widehat w^{k+1}}{k+2}.
 \label{eq:dppa-halpern}
\end{align}
\end{subequations}
The dominant computational cost of HsPPA typically lies in
evaluating the resolvent $\cJ$ in~\eqref{eq:dppm-output}.
The idea of sieving is to exploit the current output $\bar w^{k+1}$
to construct a simpler operator whose resolvent can be evaluated
more efficiently at subsequent iterates. In HPR for LP, for example,
we reduce the problem size by fixing selected variables at the
bounds attained in $\bar x^{k+1}$ and removing selected constraints
with zero multipliers in $\bar y^{k+1}$.

We organize the iterations into blocks. Each block $i$ consists
of a \emph{full step} at iteration $k_i$ using the original
resolvent $\cJ$, followed by $h_i\ge0$ \emph{sieved steps} using
a common resolvent
\[
 \cJ_i:=(\cM+\mathcal S_i)^{-1}\cM,
\]
where $\mathcal S_i:\mathcal H\rightrightarrows\mathcal H$ is
maximal monotone and $\cJ_i$ is single-valued and everywhere
defined. When $h_i=0$, we set $\mathcal S_i=\cT$ for convenience.
The indices of the full steps satisfy
\[
 k_0=0,\qquad k_{i+1}=k_i+1+h_i,\quad i\ge0.
\]
The full and sieved steps differ only in the resolvent
evaluation~\eqref{eq:dppm-output}. Specifically,
\begin{equation}
 \begin{aligned}
  \bar w^{k+1}=\cJ w^k
  &\iff \cM(w^k-\bar w^{k+1})\in\cT(\bar w^{k+1}),
  && k=k_i,\\
  \bar w^{k+1}=\cJ_i w^k
  &\iff \cM(w^k-\bar w^{k+1})\in\mathcal S_i(\bar w^{k+1}),
  && k_i<k<k_{i+1}.
 \end{aligned}
 \label{eq:dppm-sieved-output}
\end{equation}
Both steps use $\cM$ and apply the Halpern update~\eqref{eq:dppa-halpern}
with the same anchor $w^0$ and global iteration index $k$.

The main difficulty is to control the sieving error
$\nm{\cJ_i w^k-\cJ w^k}$ without evaluating $\cJ w^k$ at each
sieved step. In particular, the sieved operator $\mathcal S_i$
and the original operator $\cT$ need not have a common zero.
Our key observation is that the agreement condition
\[
 \cJ_i w^{k_i}=\cJ w^{k_i}
\]
implies that
\[
 \nm{\cJ_i w^k-\cJ w^k}
 \le \nm{w^k-w^{k_i}},
 \qquad k_i<k<k_{i+1}.
\]
At the full step $k_i$, we can bound this displacement uniformly
over all sieved resolvents satisfying the agreement condition.
This allows us to choose $h_i$ before constructing $\mathcal S_i$
while retaining the $O(1/k)$ rate for the full residual
$\nm{w^k-\cJ w^k}$.

Algorithm~\ref{alg:sieved-dppa} summarizes HsPPA with sieving.
In each block, the full step $\operatorname{HsPPA}_{\cJ}(w^k,w^0,k)$
returns the pair $(w^{k+1},\bar w^{k+1})$ defined
by~\eqref{eq:dppm-baseline}. At a sieved step, we replace
$\cJ$ by $\cJ_i$.
The procedure \textsc{SelectStepCount}
(Algorithm~\ref{alg:dppm-step-count}) determines $h_i$ using
only information available at the full step.

\begin{algorithm}[H]
\caption{HsPPA with sieving for the monotone inclusion~\eqref{eq:dppm-problem}}
\label{alg:sieved-dppa}
\begin{algorithmic}[1]
\Require An anchor $w^0\in\mathcal H$ and a step-count parameter
  $\gamma\in(0,1]$.
\State Initialize $k_0\gets0$ and $D_{-1}\gets0$.
\For{$i=0,1,\ldots$}
  \Statex \hspace{\algorithmicindent}
    \textbf{Full step with $\cJ$}
  \State $(w^{k_i+1},\bar w^{k_i+1})\gets
    \operatorname{HsPPA}_{\cJ}(w^{k_i},w^0,k_i)$.
  \If{$\nm{w^{k_i}-\bar w^{k_i+1}}=0$}
    \State \Return $\bar w^{k_i+1}$.
  \EndIf
  \Statex \hspace{\algorithmicindent}
    \textbf{Determine the number of sieved steps}
  \State $(h_i,D_i)\gets
    \hyperref[alg:dppm-step-count]
    {\text{\textsc{SelectStepCount}}}
    \bigl(k_i,w^0,w^{k_i},w^{k_i+1},
    \bar w^{k_i+1},D_{i-1},\gamma\bigr)$.
  \State $k_{i+1}\gets k_i+1+h_i$.
  \Statex \hspace{\algorithmicindent}
    \textbf{Sieved steps with $\cJ_i$}
  \If{$h_i>0$}
    \State Choose $\mathcal S_i$ such that its resolvent
      $\cJ_i$ satisfies~\eqref{eq:dppa-agreement}.
    \For{$k=k_i+1,\ldots,k_{i+1}-1$}
      \State $(w^{k+1},\bar w^{k+1})\gets
        \operatorname{HsPPA}_{\cJ_i}(w^k,w^0,k)$.
    \EndFor
  \EndIf
\EndFor
\end{algorithmic}
\end{algorithm}

Subsection~\ref{app:agreement} establishes the agreement criterion
and the resulting sieving error bound.
Subsection~\ref{app:potential} derives a computable rule for
selecting the number of sieved steps.
Subsection~\ref{app:full} establishes the iteration complexity
of HsPPA with sieving and proves convergence under a finiteness
assumption on the resolvent family.
Finally, Subsection~\ref{app:lp-sieving} specializes the general
results to HPR with sieving and establishes the KKT residual
bounds for the original LP.

\subsection{Selecting an operator that preserves the full output}
\label{app:agreement}

We first establish a criterion for selecting the sieved operator
$\mathcal S_i$ such that its resolvent $\cJ_i$ agrees with the
original resolvent $\cJ$ at the start of block $i$, i.e.,
\begin{equation}
 \cJ_i w^{k_i}=\cJ w^{k_i}=\bar w^{k_i+1}.
 \label{eq:dppa-agreement}
\end{equation}
By~\eqref{eq:dppm-sieved-output}, the full step gives
\begin{equation}
 \cM e_i\in\cT(\bar w^{k_i+1}),\qquad
 e_i:=w^{k_i}-\bar w^{k_i+1}.
 \label{eq:full-hpr-update}
\end{equation}
The following proposition shows that, to ensure
\eqref{eq:dppa-agreement}, it suffices to retain the single point
$(\bar w^{k_i+1},\cM e_i)$ on the graph of $\cT$ when constructing
$\mathcal S_i$. This provides a criterion for selecting
$\mathcal S_i$ without evaluating $\cJ_i$.

\begin{proposition}[Agreement and sieving error]
\label{prop:dppm-agreement}
Consider a nonterminal block $i$ of
Algorithm~\ref{alg:sieved-dppa}. Then the following statements hold.

\smallskip\noindent\textup{(i) Agreement criterion.}
The agreement condition~\eqref{eq:dppa-agreement} holds if and
only if
\begin{equation}
 \cM e_i\in\mathcal S_i(\bar w^{k_i+1}).
 \label{eq:dppa-graph}
\end{equation}

\noindent\textup{(ii) Sieving error bound.}
The reflected resolvents $\cF:=2\cJ-\cI$ and
$\cF_i:=2\cJ_i-\cI$ are nonexpansive in the $\cM$-seminorm,
where $\cI$ denotes the identity operator.
If~\eqref{eq:dppa-graph} holds, then
\begin{equation}
 \nm{\cJ_i w-\cJ w}\le\nm{w-w^{k_i}},
 \qquad w\in\mathcal H.
 \label{eq:sieving-error-bound}
\end{equation}
\end{proposition}
\begin{proof}
\textup{(i)} By the definition of $\cJ_i$, we have
\[
 \cJ_i w^{k_i}=\bar w^{k_i+1}
 \iff
 \cM(w^{k_i}-\bar w^{k_i+1})
 \in\mathcal S_i(\bar w^{k_i+1}),
\]
which proves the equivalence.

\smallskip\noindent\textup{(ii)}
For any $u,v\in\mathcal H$, the monotonicity of $\cT$ gives
\[
 \nm{u-v}^2-\nm{\cF u-\cF v}^2
 =4\ip{\cJ u-\cJ v}{(u-\cJ u)-(v-\cJ v)}
 \ge0.
\]
Thus, $\cF$ is nonexpansive in the $\cM$-seminorm.
The same argument applies to $\cF_i$ with $\mathcal S_i$
in place of $\cT$. Suppose that~\eqref{eq:dppa-graph} holds. By part~\textup{(i)},
$\cF_i w^{k_i}=\cF w^{k_i}$. Hence, for any $w\in\mathcal H$,
the triangle inequality and the nonexpansiveness of $\cF_i$
and $\cF$ yield
\[
 \begin{aligned}
 \nm{\cJ_i w-\cJ w}
 &=\tfrac12\nm{\cF_i w-\cF w}\\
 &\le\tfrac12\nm{\cF_i w-\cF_i w^{k_i}}
     +\tfrac12\nm{\cF w-\cF w^{k_i}}\\
 &\le\nm{w-w^{k_i}},
 \end{aligned}
\]
as desired. \qed
\end{proof}

The constant $1$ in~\eqref{eq:sieving-error-bound} is sharp
under the agreement condition alone. To see this, let
$\mathcal H=\mathbb R$, $\cM=\cI$, $\cT=N_{\{0\}}$, and
$\mathcal S_i(w)=\{1\}$ for all $w\in\mathbb R$, where
$N_{\{0\}}$ denotes the normal cone operator of $\{0\}$.
Then $\cJ w=0$ and $\cJ_i w=w-1$. Taking $w^{k_i}=1$,
we have $\cJ_i w^{k_i}=\cJ w^{k_i}=0$ and
\[
 |\cJ_i w-\cJ w|=|w-w^{k_i}|,
 \qquad w\in\mathbb R.
\]

It is worth noting that~\eqref{eq:dppa-graph} does not require
$\mathcal S_i$ to have a zero, as illustrated by the above
example. For HPR, the
\hyperlink{proof-lp-agreement}{proof of Proposition~\ref*{prop:full-step-agreement}}
verifies~\eqref{eq:dppa-graph} even when the reduced LP is
infeasible. Since~\eqref{eq:sieving-error-bound} holds uniformly over all
sieved operators satisfying~\eqref{eq:dppa-graph}, it remains
to derive an upper bound on $\nm{w^k-w^{k_i}}$ using only
information available at the full step $k_i$.

\subsection{Selecting the number of sieved steps}
\label{app:potential}

For a fixed $\gamma\in(0,1]$, we choose the number $h_i$ of
sieved steps in each block to ensure the full residual bound
\begin{equation}
 \nm{w^k-\cJ w^k}\le\frac{d}{1+\gamma k}
 \label{eq:dppa-full}
\end{equation}
at every iteration $k$. The difficulty is that $d$ is generally
unknown and we do not evaluate $\cJ w^k$ at a sieved step.

Consider a nonterminal block $i$. We require~\eqref{eq:dppa-full}
at $k=k_i+1+s$ for $s=0,\ldots,h_i$, where $s$ counts the sieved
steps completed since the full step. In particular, $s=h_i$
corresponds to the input to the next full step.

At iteration $k_i$, we compute a lower bound $\sqrt{D_i}$ on $d$
and an upper bound $r_i(s)$ on the displacement
$\nm{w^{k_i+1+s}-w^{k_i}}$. Let $e_i$ be defined
by~\eqref{eq:full-hpr-update}. Since the block is nonterminal,
$\nm{e_i}>0$. Starting from $D_{-1}=0$, we set
\begin{equation}
 D_i=\max\left\{D_{i-1},\,
 \frac{\max\{0,\ip{e_i}{w^0-\bar w^{k_i+1}}\}^2}{\nm{e_i}^2}
 \right\}.
 \label{eq:dppm-scale-update}
\end{equation}
For each integer $s\ge0$, define
\begin{equation}
 r_i(s)=\frac{s+1}{k_i+s+2}
 \left[(k_i+2)\nm{w^{k_i+1}-w^{k_i}}+s\nm{e_i}\right].
 \label{eq:dppm-radius}
\end{equation}
The following lemma shows that, for any proposed $h_i>0$, it
suffices to check a single scalar inequality at $s=h_i$ to
ensure~\eqref{eq:dppa-full} throughout the block.

\Needspace{12\baselineskip}
\begin{lemma}[Sufficient condition for the full residual bound]
\label{lem:dppm-step-count}
Suppose that~\eqref{eq:dppm-solvability} holds. Consider
Algorithm~\ref{alg:sieved-dppa} with $D_i$ updated
by~\eqref{eq:dppm-scale-update} and $h_i$ chosen arbitrarily
among the nonnegative integers in each nonterminal block $i$.
Then, for every such block,
\begin{subequations}
\begin{align}
 0\le\sqrt{D_i}&\le d,
 \label{eq:dppm-scale}\\
 \nm{w^{k_i+1+s}-w^{k_i}}&\le r_i(s),
 \qquad s=0,\ldots,h_i.
 \label{eq:dppm-displacement}
\end{align}
\end{subequations}
Moreover, the full residual bound~\eqref{eq:dppa-full} holds at
every iteration if, in each nonterminal block $i$, $h_i$ is
either zero or a positive integer $s$ satisfying
\begin{equation}
 r_i(s)\le\frac{\sqrt{(1-\gamma)D_i}}{1+\gamma(k_i+1+s)}.
 \label{eq:dppm-test}
\end{equation}
\end{lemma}
\begin{proof}
\emph{(i) Lower bound on the initial distance.}
For any $w\in\mathcal H$, let $e:=w-\cJ w$.
Since $\cM e\in\cT(\cJ w)$ and $0\in\cT(z)$ for every $z\in Z$,
the monotonicity of $\cT$ gives $\ip{e}{\cJ w-z}\ge0$. Hence
\[
 \ip{e}{w^0-\cJ w}\le\ip{e}{w^0-z}
 \le\nm{e}\nm{w^0-z},\qquad z\in Z.
\]
Taking the infimum over $z\in Z$ yields
\[
 \max\{0,\ip{e}{w^0-\cJ w}\}\le d\nm{e}.
\]
Applying this inequality at $w=w^{k_i}$ and using
\eqref{eq:dppm-scale-update} with $D_{-1}=0$ proves
\eqref{eq:dppm-scale} by induction.

\smallskip\noindent\emph{(ii) Upper bound on the displacement.}
By~\eqref{eq:dppa-agreement},
$\cF_i w^{k_i}=\cF w^{k_i}=w^{k_i}-2e_i$.
Thus every step in block $i$, including the full step, satisfies
\[
 (k+2)w^{k+1}=w^0+(k+1)\cF_i w^k,
 \qquad k_i\le k<k_{i+1}.
\]
For this block, set $\Delta_t:=w^{k_i+t}-w^{k_i}$.
Subtracting the update at $k_i$ from that at $k_i+t$ gives,
for $t=0,\ldots,h_i$,
\[
 \begin{aligned}
 (k_i+t+2)\Delta_{t+1}
 &=(k_i+t+1)(\cF_i w^{k_i+t}-\cF_i w^{k_i})\\
 &\quad +(k_i+2)\Delta_1-2t e_i.
 \end{aligned}
\]
By the nonexpansiveness of $\cF_i$ in
Proposition~\ref{prop:dppm-agreement},
\[
 (k_i+t+2)\nm{\Delta_{t+1}}-(k_i+t+1)\nm{\Delta_t}
 \le(k_i+2)\nm{\Delta_1}+2t\nm{e_i}.
\]
Summing over $t=0,\ldots,s$ and using $\Delta_0=0$ yields
\[
 (k_i+s+2)\nm{\Delta_{s+1}}
 \le(s+1)\bigl[(k_i+2)\nm{\Delta_1}+s\nm{e_i}\bigr],
\]
which proves~\eqref{eq:dppm-displacement}.

\smallskip\noindent\emph{(iii) A sufficient bound on the potential.}
For $w\in\mathcal H$ and $k\ge0$, define
\begin{equation}
 V_k(w):=(k+1)\bigl(k\nm{e}^2+\ip{e}{w-w^0}\bigr),
 \qquad e=w-\cJ w.
 \label{eq:target-potential}
\end{equation}
Since $w-w^0=e-(w^0-\cJ w)$, part~\textup{(i)} gives
\[
 V_k(w)\ge(k+1)^2\nm{e}^2-(k+1)d\nm{e}.
\]
Solving this quadratic inequality for $\nm{e}$ yields
\begin{equation}
 \nm{w-\cJ w}\le\frac{d+\sqrt{d^2+4V_k(w)}}{2(k+1)}.
 \label{eq:target-anchor}
\end{equation}
Thus $V_k(w^k)\le0$ suffices to obtain the bound $d/(k+1)$.
For $\gamma<1$, the potential may be positive while
\eqref{eq:dppa-full} still holds. Indeed, the right-hand side
of~\eqref{eq:target-anchor} at $w=w^k$ is at most $d/(1+\gamma k)$
if and only if
\begin{equation}
 V_k(w^k)\le\frac{(1-\gamma)k(k+1)}{(1+\gamma k)^2}\,d^2.
 \label{eq:target-accepted-potential}
\end{equation}

\smallskip\noindent\emph{(iv) Preservation of the potential bound.}
We prove~\eqref{eq:target-accepted-potential} by induction on $k$.
The bound holds at $k=0$ since $V_0(w^0)=0$.
For $k\ge1$, the Halpern update~\eqref{eq:dppa-halpern} gives
$w^k-w^0=k(\widehat w^k-w^k)$. Substituting this identity and
$2(w^k-\cJ w^k)=w^k-\cF w^k$ into~\eqref{eq:target-potential}
and completing the square yields
\begin{equation}
 \begin{aligned}
 4V_k(w^k)
 &=k(k+1)\bigl(\nm{\widehat w^k-\cF w^k}^2
               -\nm{\widehat w^k-w^k}^2\bigr)\\
 &=k(k+1)\nm{\widehat w^k-\cF w^k}^2
   -\frac{k}{k+1}\nm{\widehat w^k-w^0}^2.
 \end{aligned}
 \label{eq:step-count-coefficients}
\end{equation}
We distinguish two cases according to the step that produced $w^k$.

\smallskip\noindent\emph{Full step.}
Suppose that $k-1=k_i$. Then $\widehat w^k=\cF w^{k-1}$.
Using $(k+1)w^k=w^0+k\cF w^{k-1}$ in~\eqref{eq:target-potential}
at $k-1$, we obtain
\[
 4V_{k-1}(w^{k-1})
 =k(k+1)\bigl(\nm{w^k-w^{k-1}}^2-\nm{\widehat w^k-w^k}^2\bigr).
\]
Subtracting this identity from~\eqref{eq:step-count-coefficients}
and using the nonexpansiveness of $\cF$ yields
\[
 \begin{aligned}
 &V_k(w^k)-V_{k-1}(w^{k-1})\\
 &\quad=\frac{k(k+1)}4
 \bigl(\nm{\cF w^k-\cF w^{k-1}}^2-\nm{w^k-w^{k-1}}^2\bigr)
 \le0.
 \end{aligned}
\]
Since the right-hand side of~\eqref{eq:target-accepted-potential}
is nondecreasing in $k$, the induction hypothesis gives
\eqref{eq:target-accepted-potential} at $k$. This also covers
the case $h_i=0$.

\smallskip\noindent\hypertarget{proof-sieved-step-count}{}%
\emph{Sieved step.}
Suppose that $k=k_i+1+s$ with $1\le s\le h_i$.
Then $\widehat w^k=\cF_i w^{k-1}$.
Since $\cF_i$ and $\cF$ agree at $w^{k_i}$, their nonexpansiveness
and~\eqref{eq:dppm-displacement} give
\[
 \begin{aligned}
 \nm{\widehat w^k-\cF w^k}
 &\le\nm{\cF_i w^{k-1}-\cF_i w^{k_i}}
     +\nm{\cF w^k-\cF w^{k_i}}\\
 &\le\nm{\Delta_s}+\nm{\Delta_{s+1}}\\
 &\le r_i(s-1)+r_i(s)\le2r_i(s).
 \end{aligned}
\]
Here we used the fact that $r_i(s)$ is nondecreasing in $s$
by~\eqref{eq:dppm-radius}. Since the right-hand side
of~\eqref{eq:dppm-test} is nonincreasing in $s$, the test at
$s=h_i$ also holds for every $s=1,\ldots,h_i$. Dropping the
nonpositive term in~\eqref{eq:step-count-coefficients} and
applying~\eqref{eq:dppm-test} and~\eqref{eq:dppm-scale}, we obtain
\begin{equation}
 \frac{V_k(w^k)}{k(k+1)}
 \le r_i(s)^2
 \le\frac{(1-\gamma)D_i}{(1+\gamma k)^2}
 \le\frac{(1-\gamma)d^2}{(1+\gamma k)^2}.
 \label{eq:sieved-potential-bound}
\end{equation}
This proves~\eqref{eq:target-accepted-potential} for all
$s=1,\ldots,h_i$, including $k=k_{i+1}$ when $s=h_i$.
The induction is complete, and~\eqref{eq:target-anchor}
yields~\eqref{eq:dppa-full}.\qed
\end{proof}

The test~\eqref{eq:dppm-test} is uniform over all sieved operators
$\mathcal S_i$ satisfying~\eqref{eq:dppa-agreement}. We can
therefore select $h_i$ before constructing $\mathcal S_i$.
If~\eqref{eq:dppm-test} fails at $s=1$, we set $h_i=0$.
Otherwise, we select the largest positive integer satisfying
the test. Such an integer exists because $\nm{e_i}>0$ implies
$r_i(s)\to\infty$ as $s\to\infty$.
Algorithm~\ref{alg:dppm-step-count} implements this rule by
doubling and bisection in $O(\log(h_i+2))$ scalar tests.
When $\gamma=1$, the right-hand side of~\eqref{eq:dppm-test}
vanishes, whereas $r_i(1)>0$. Thus $h_i=0$ in every block,
and we recover HsPPA without sieving.

\begin{algorithm}[H]
\caption{\textsc{SelectStepCount}}
\label{alg:dppm-step-count}
\begin{algorithmic}[1]
\Require $k_i,w^0,w^{k_i},w^{k_i+1},\bar w^{k_i+1},D_{i-1},\gamma$.
\Ensure The number $h_i$ of sieved steps and the updated lower
  bound $D_i$ on $d^2$.
\State $e_i\gets w^{k_i}-\bar w^{k_i+1}$.
\State Compute $\nm{e_i}$ and $\nm{w^{k_i+1}-w^{k_i}}$.
\State Update $D_i$ by~\eqref{eq:dppm-scale-update}.
\State $(h_-,h_+)\gets(0,1)$.
\While{\eqref{eq:dppm-test} holds at $s=h_+$}
  \State $(h_-,h_+)\gets(h_+,2h_+)$.
\EndWhile
\While{$h_+-h_->1$}
  \State $s\gets\lfloor(h_-+h_+)/2\rfloor$.
  \If{\eqref{eq:dppm-test} holds at $s$}
    \State $h_-\gets s$.
  \Else
    \State $h_+\gets s$.
  \EndIf
\EndWhile
\State \Return $(h_-,D_i)$.
\end{algorithmic}
\end{algorithm}

\subsection{Residual bounds and convergence}
\label{app:full}

Lemma~\ref{lem:dppm-step-count} bounds the full residual at $w^k$.
At a sieved step, however, the computed output $\bar w^{k+1}$
may differ from the full output
\[
 \bar w_{\mathrm{full}}^{k+1}:=\cJ w^k.
\]
We now establish $O(1/k)$ bounds on both the sieving error and
the resolvent residual of the original inclusion at $\bar w^{k+1}$,
where $k$ counts both full and sieved steps.

\Needspace{12\baselineskip}
\begin{theorem}[Iteration complexity of HsPPA with sieving]
\label{thm:sieved-dppa}
Suppose that $Z=\cT^{-1}(0)\ne\varnothing$.
Let $\{(w^k,\bar w^{k+1})\}$ be the sequence generated by
Algorithm~\ref{alg:sieved-dppa} with fixed $w^0\in\mathcal H$,
$\cM$, and $\gamma\in(0,1]$. Then, at every iteration $k$,
\begin{align}
 \nm{w^k-\cJ w^k}
 &\le \frac{\operatorname{dist}_{\cM}(w^0,Z)}{1+\gamma k},
 \notag\\
 \nm{\bar w^{k+1}-\cJ w^k}
 &\le \frac{\sqrt{1-\gamma}\,
 \operatorname{dist}_{\cM}(w^0,Z)}{1+\gamma k},
 \label{eq:dppa-error}\\
 \nm{\bar w^{k+1}-\cJ\bar w^{k+1}}
 &\le \frac{(1+\sqrt{1-\gamma})\,
 \operatorname{dist}_{\cM}(w^0,Z)}{1+\gamma k}.
 \label{eq:dppa-computed}
\end{align}
If the algorithm terminates at iteration $k$, then
$\bar w^{k+1}\in Z$.
\end{theorem}
\begin{proof}
The first bound follows directly from
Lemma~\ref{lem:dppm-step-count}, since
Algorithm~\ref{alg:dppm-step-count} selects $h_i$ to be either
zero or a positive integer satisfying~\eqref{eq:dppm-test}.

The sieving error vanishes at every full step. At a sieved step
$k_i<k<k_{i+1}$, write $k=k_i+1+s$, where $0\le s<h_i$.
By~\eqref{eq:sieving-error-bound}, \eqref{eq:dppm-displacement},
the monotonicity of $r_i$, and~\eqref{eq:dppm-test}, we have
\begin{equation}
 \nm{\bar w^{k+1}-\cJ w^k}
 \le\nm{w^k-w^{k_i}}
 \le r_i(s)\le r_i(h_i)
 \le\frac{\sqrt{(1-\gamma)D_i}}{1+\gamma k_{i+1}}.
 \label{eq:dppa-motion-error}
\end{equation}
Since $k<k_{i+1}$ and $\sqrt{D_i}\le d$ by~\eqref{eq:dppm-scale},
this proves~\eqref{eq:dppa-error}.

By Proposition~\ref{prop:dppm-agreement}\textup{(ii)}, both
$\cJ=(\cI+\cF)/2$ and $\cI-\cJ=(\cI-\cF)/2$ are nonexpansive
in the $\cM$-seminorm. Hence
\[
 \begin{aligned}
 \nm{(\cI-\cJ)\bar w^{k+1}}
 &\le \nm{\bar w^{k+1}-\cJ w^k}
       +\nm{\cJ w^k-\cJ(\cJ w^k)}\\
 &\le \nm{\bar w^{k+1}-\cJ w^k}+\nm{w^k-\cJ w^k}.
 \end{aligned}
\]
Combining~\eqref{eq:dppa-error} and~\eqref{eq:dppa-full}
yields~\eqref{eq:dppa-computed}.

Finally, if the algorithm terminates at $k=k_i$, then
$\nm{e_i}=0$. Since $\cM\succeq0$, it follows
from~\eqref{eq:full-hpr-update} that
$0=\cM e_i\in\cT(\bar w^{k_i+1})$.
Thus $\bar w^{k_i+1}\in Z$.\qed
\end{proof}

At the full output $\cJ w^k$, the resolvent inclusion
and~\eqref{eq:dppa-full} give
\[
\begin{aligned}
 v^k&:=\cM(w^k-\cJ w^k)\in\cT(\cJ w^k),\\
 \norm{v^k}
 &\le\sqrt{\norm{\cM}}\,\nm{w^k-\cJ w^k}
  \le\frac{\sqrt{\norm{\cM}}\,d}{1+\gamma k}.
\end{aligned}
\]
At a sieved step, however, $\cM(w^k-\bar w^{k+1})$ belongs
to $\mathcal S_i(\bar w^{k+1})$ and need not belong to
$\cT(\bar w^{k+1})$. Nevertheless, \eqref{eq:dppa-computed}
provides an $O(1/k)$ bound on the resolvent residual of the
original inclusion at the computed output $\bar w^{k+1}$.
For LPs, we further establish an $O(1/k)$ bound on the KKT
residual of the original LP at $\bar w^{k+1}$ in
Subsection~\ref{app:lp-sieving}.

The residual bounds in Theorem~\ref{thm:sieved-dppa} allow
infinitely many distinct resolvents. To establish convergence
of the full and computed outputs, we impose the following
additional assumption.

\Needspace{6\baselineskip}
\begin{assumption}[Finiteness of the resolvent family]
\label{ass:resolvent-family}
The resolvent family $\{\cJ,\cJ_0,\cJ_1,\ldots\}$ contains only finitely
many distinct resolvents.
\end{assumption}

Assumption~\ref{ass:resolvent-family} allows the sieved resolvent
to change infinitely often. For LPs and linearly constrained
convex quadratic programs, it holds whenever sieving only removes
constraints or fixes variables at prescribed bounds, as in
Algorithm~\ref{alg:sieving-choose-boxes}. These choices yield
finitely many KKT operators and hence, for fixed $\cM$, finitely
many resolvents.

\Needspace{14\baselineskip}
\begin{theorem}[Convergence of HsPPA with sieving]
\label{thm:target-convergence}
Suppose that $Z=\cT^{-1}(0)\ne\varnothing$ and that
Assumption~\ref{ass:resolvent-family} holds. Let
$\{(w^k,\bar w^{k+1})\}_{k\ge0}$ be an infinite sequence
generated by Algorithm~\ref{alg:sieved-dppa} with fixed
$w^0\in\mathcal H$, $\cM$, and $\gamma\in(0,1]$.
Then there exists $w^*\in Z$ such that
\[
 \nm{w^k-w^*}\to0,\qquad
 \norm{\bar w_{\mathrm{full}}^{k+1}-w^*}\to0,\qquad
 \norm{\bar w^{k+1}-w^*}\to0.
\]
Moreover, every sieved resolvent used in infinitely many blocks
fixes $w^*$.
\end{theorem}
\begin{proof}
\emph{(i) Boundedness and vanishing residuals.}
Since $\mathcal H$ is finite dimensional and $\cM\succeq0$,
we can write $\cM=\mathcal C\mathcal C^*$, where
$\mathcal C:\mathcal U\to\mathcal H$ is injective and
$\mathcal C^*:\mathcal H\to\mathcal U$ is surjective for some
finite-dimensional Hilbert space $\mathcal U$.
Define the shadow sequence by $u^k:=\mathcal C^*w^k$.
Since $\norm{\mathcal C^*w}=\nm{w}$,
Proposition~\ref{prop:dppm-agreement}\textup{(ii)} implies that
the reduced reflections
\[
 \widetilde{\cF}(\mathcal C^*w):=\mathcal C^*\cF w,\qquad
 \widetilde{\cF}_i(\mathcal C^*w):=\mathcal C^*\cF_i w
\]
are well defined and nonexpansive on $\mathcal U$. Moreover,
$\operatorname{Fix}\widetilde{\cF}=\mathcal C^*Z$ by
\cite[Proposition~2.5]{sun2025dppm} with relaxation parameter $2$.

For each $k$, let $i$ satisfy $k_i\le k<k_{i+1}$.
By~\eqref{eq:dppa-agreement}, $\bar w^{k+1}=\cJ_i w^k$
also holds at the full step $k=k_i$. Applying $\mathcal C^*$ to
\eqref{eq:dppa-halpern} and using~\eqref{eq:dppa-error} yields
\begin{align}
 (k+2)u^{k+1}&=u^0+(k+1)\widetilde{\cF}_i u^k,\notag\\
 \norm{\widetilde{\cF}_i u^k-\widetilde{\cF}u^k}
 &=2\nm{\bar w^{k+1}-\cJ w^k}
 \le\frac{2\sqrt{1-\gamma}\,d}{1+\gamma k}.
 \label{eq:reflection-error}
\end{align}
Fix $z\in Z$. Since $\widetilde{\cF}$ is nonexpansive and fixes
$\mathcal C^*z$, we obtain
\[
 (k+2)\norm{u^{k+1}-\mathcal C^*z}
 \le\norm{u^0-\mathcal C^*z}+(k+1)\norm{u^k-\mathcal C^*z}
 +\frac{2\sqrt{1-\gamma}\,d}{\gamma},
\]
where we used $(k+1)/(1+\gamma k)\le1/\gamma$.
It follows by induction that, for all $k\ge0$,
$\norm{u^k-\mathcal C^*z}\le\norm{u^0-\mathcal C^*z}
+2\sqrt{1-\gamma}\,d/\gamma$, and hence $\{u^k\}$ is bounded.
Furthermore, since
$\norm{u^k-\widetilde{\cF}u^k}=2\nm{w^k-\cJ w^k}$,
\eqref{eq:dppa-full} and \eqref{eq:reflection-error} yield
\begin{equation}
 \norm{u^k-\widetilde{\cF}u^k}\to0,\qquad
 \norm{u^k-\widetilde{\cF}_i u^k}\to0
 \quad\text{as }k\to\infty.
 \label{eq:convergence-residuals}
\end{equation}

\smallskip\noindent\emph{(ii) Convergence of the shadow sequence.}
Since $\mathcal U$ is finite dimensional, the set of cluster
points of $\{u^k\}$ is nonempty and compact. Choose a cluster
point $u^*$ nearest to $u^0$. Then
\[
 \norm{u^0-u^*}=\liminf_{k\to\infty}\norm{u^k-u^0}.
\]
The key observation is that, for all sufficiently large $k$,
if $u^k$ is close enough to $u^*$, then the reflection used at
iteration $k$ fixes $u^*$.

By Assumption~\ref{ass:resolvent-family}, the quantities
$\norm{\widetilde{\cF}_i u^*-u^*}$ take only finitely many
distinct values. Choose $r>0$ such that every positive value
exceeds $3r$. By~\eqref{eq:convergence-residuals}, there exists
$K$ such that $\norm{u^k-\widetilde{\cF}_i u^k}\le r$ for all
$k\ge K$. If, in addition, $\norm{u^k-u^*}\le r$, then
\[
 \norm{\widetilde{\cF}_i u^*-u^*}
 \le 2\norm{u^k-u^*}+\norm{u^k-\widetilde{\cF}_i u^k}
 \le 3r.
\]
Thus $\widetilde{\cF}_i u^*=u^*$ whenever $k\ge K$ and
$\norm{u^k-u^*}\le r$.

Fix $\varepsilon\in(0,r]$. By the choice of $u^*$, there exists
$K_\varepsilon\ge K$ such that
\[
 \norm{u^0-u^*}^2-\norm{u^{k+1}-u^0}^2\le\varepsilon^2
 \qquad\text{for all } k\ge K_\varepsilon.
\]
If $k\ge K_\varepsilon$ and $\norm{u^k-u^*}\le\varepsilon$,
then $\widetilde{\cF}_i$ fixes $u^*$. Hence the Halpern update
and the nonexpansiveness of $\widetilde{\cF}_i$ give
\[
 \begin{aligned}
 (k+2)\norm{u^{k+1}-u^*}^2
 &=(k+1)\norm{\widetilde{\cF}_i u^k-u^*}^2+\norm{u^0-u^*}^2\\
 &\quad-\frac{k+2}{k+1}\norm{u^{k+1}-u^0}^2\\
 &\le(k+1)\norm{u^k-u^*}^2+\varepsilon^2
 \le(k+2)\varepsilon^2.
 \end{aligned}
\]
Since $u^*$ is a cluster point, there exists
$N_\varepsilon\ge K_\varepsilon$ such that
$\norm{u^{N_\varepsilon}-u^*}\le\varepsilon$.
By induction, $\norm{u^k-u^*}\le\varepsilon$ for all
$k\ge N_\varepsilon$. Thus $u^k\to u^*$.

\smallskip\noindent\emph{(iii) Norm convergence of the outputs.}
By~\eqref{eq:convergence-residuals} and the continuity of
$\widetilde{\cF}$, we have
$u^*\in\operatorname{Fix}\widetilde{\cF}=\mathcal C^*Z$.
Choose $w^*\in Z$ such that $\mathcal C^*w^*=u^*$. Then
\[
 \nm{w^k-w^*}=\norm{u^k-u^*}\to0,\qquad
 \cM w^k=\mathcal C u^k\to\cM w^*.
\]

The convergence of $\cM w^k$ suffices to establish norm
convergence of both outputs, even when $\cM$ is singular.
Indeed, since $\cM$ is maximal monotone with full domain,
$\cM+\cT$ and $\cM+\mathcal S_j$ are maximal monotone for
each fixed $j$ by~\cite[Corollary~12.44]{rockafellar1998variational}.
Their inverses are therefore maximal monotone. By the standing
assumptions on the resolvents, both inverses are single-valued
at $\cM w^*$ and hence continuous there by
\cite[Theorem~12.63(c)]{rockafellar1998variational}. Consequently,
\[
 \begin{aligned}
 \bar w_{\mathrm{full}}^{k+1}
 &=(\cM+\cT)^{-1}(\cM w^k)\to(\cM+\cT)^{-1}(\cM w^*)
 =w^*,\\
 \cJ_j w^k
 &=(\cM+\mathcal S_j)^{-1}(\cM w^k)\to(\cM+\mathcal S_j)^{-1}(\cM w^*)
 =\cJ_j w^*.
 \end{aligned}
\]

Suppose that $\cJ_j$ is used in infinitely many blocks.
Passing to the limit in $\cJ_j w^{k_i}=\cJ w^{k_i}$ along
these blocks gives $\cJ_j w^*=w^*$. By
Assumption~\ref{ass:resolvent-family}, all sufficiently late
blocks use one of the finitely many resolvents that recur
infinitely often. Since $\cJ_j w^k\to w^*$ for each of these
resolvents, we conclude that $\bar w^{k+1}=\cJ_i w^k\to w^*$.\qed
\end{proof}

\Needspace{8\baselineskip}
\subsection{Application to HPR with sieving}
\label{app:lp-sieving}

We now specialize the preceding results to HPR with sieving.
The main step is to bound the KKT residual of the original LP
at an output computed from a reduced LP.

\begingroup
\renewcommand{\proofname}{Proof of Theorem~\ref{thm:target-lp}.}
\begin{proof}
\hypertarget{proof-sieved-lp}{}%
For each pair of nonempty closed boxes $(K_i,C_i)$, the KKT
operator $\mathcal S_i:=\cT_{K_i,C_i}$ is maximal monotone, as
in~\eqref{eq:T}. The HPR updates with $K$ and $C$ replaced by
$K_i$ and $C_i$ define a single-valued resolvent on the entire
space. By~\eqref{eq:hpr-dppm} and
Proposition~\ref{prop:full-step-agreement},
Algorithm~\ref{alg:target-progress} is therefore an instance of
Algorithm~\ref{alg:sieved-dppa} with $Z=\cT^{-1}(0)$ for the
original LP. Theorem~\ref{thm:sieved-dppa} yields
\eqref{eq:target-residual-bound} and the assertion on termination.

\smallskip\noindent\emph{KKT residual at the full output.}
Since $\cM(w-\cJ w)\in\cT(\cJ w)$, the projection estimate in
the proof of Theorem~\ref{thm:hpr-complexity} gives
\begin{equation}
 \norm{\cR(\cJ w)}
 \le\norm{\cM(w-\cJ w)}
 \le\sqrt{\norm{\cM}}\,\nm{w-\cJ w}.
 \label{eq:target-residual-conversion}
\end{equation}
Taking $w=w^k$ and applying~\eqref{eq:dppa-full} yields
\eqref{eq:target-lp-kkt}. At a full step, $\bar w^{k+1}=\cJ w^k$,
so~\eqref{eq:computed-lp-kkt} follows as well.

\smallskip\noindent\emph{KKT residual at a sieved output.}
Fix $k_i<k<k_{i+1}$. We show that
\begin{equation}
 \norm{\cR(\bar w^{k+1})}
 \le \sqrt{\norm{\cM}}\,\nm{w^k-\bar w_{\mathrm{full}}^{k+1}}
      +\sqrt{2\norm{\cM}}\,\nm{w^k-w^{k_i}}.
 \label{eq:sieved-kkt-conversion}
\end{equation}
The first term is the bound in~\eqref{eq:target-residual-conversion}
at the same input $w^k$. The second bounds the additional error
due to fixing variables and removing constraints.

For brevity, write $I:=I^i$, $J:=J^i$, $\rho:=\nm{w^k-w^{k_i}}$,
$\bar w:=\cJ_i w^k$, and $\tilde w:=\cJ w^k$.
By the resolvent inclusions and~\eqref{eq:preconditioner},
\[
 \begin{aligned}
 \bar g=(\bar g_y,0,\bar g_x)
 &:=\cM(w^k-\bar w)\in\cT_{K_i,C_i}(\bar w),\\
 g=(g_y,0,g_x)
 &:=\cM(w^k-\tilde w)\in\cT(\tilde w).
 \end{aligned}
\]
It follows from~\eqref{eq:dppa-motion-error} that
\[
 \norm{\bar g-g}
 \le\sqrt{\norm{\cM}}\,\nm{\bar w-\tilde w}
 \le\sqrt{\norm{\cM}}\,\rho.
\]

\smallskip\noindent\emph{(i) Fixed variables.}
Let $\xi^\ell:=x^\ell+\sigma(A^*y^\ell-c)$. Since $\cT_1\succeq0$,
\eqref{eq:preconditioner} gives
$\norm{\xi^k-\xi^{k_i}}\le\sqrt{\sigma}\,\rho$.
The $z$- and $x$-updates yield
\[
 \bar x=\Pi_{C_i}(\xi^k),\qquad
 \tilde x=\Pi_C(\xi^k),\qquad
 \bar x-\sigma\bar z=\xi^k.
\]
The two projections agree on $\overline J$. On $J$, the variables
are fixed at $\bar x_J^{k_i+1}=(\Pi_C(\xi^{k_i}))_J$.
Since projection onto a box acts coordinatewise, we have
\[
 \norm{\bar x-\tilde x}
 =\norm{(\Pi_C(\xi^{k_i})-\Pi_C(\xi^k))_J}
 \le\norm{(\xi^{k_i}-\xi^k)_J}
 \le\sqrt{\sigma}\,\rho.
\]

Consider the second component
$b:=\bar x-\Pi_C(\bar x-\bar z)$ of $\cR(\bar w)$.
Since $\bar x=\Pi_{C_i}(\bar x-\bar z)$, we have
$b_{\overline J}=0$. On $J$, we use
$\bar x_J=\bar x_J^{k_i+1}$ and the full-step identity
$\bar x^{k_i+1}=\Pi_C(\bar x^{k_i+1}-\bar z^{k_i+1})$.
By the nonexpansiveness of the coordinatewise projection,
\[
 \norm{b}=\norm{b_J}
 \le\norm{\bar z_J-\bar z_J^{k_i+1}}
 =\sigma^{-1}\norm{(\xi^k-\xi^{k_i})_J}
 \le\frac{\rho}{\sqrt{\sigma}}.
\]

\smallskip\noindent\emph{(ii) Removed constraints.}
The inclusion $\bar g\in\cT_{K_i,C_i}(\bar w)$ implies that
$A\bar x-\bar g_y$ maximizes $\inner{-\bar y}{s}$ over $K_i$.
Since the coordinates in $I$ are unrestricted in $K_i$, we have $\bar y_I=0$.
Replacing these coordinates of $A\bar x-\bar g_y$ by those
of $A\tilde x-g_y\in K$ therefore preserves the objective value.
The resulting vector is $A\bar x-a$, where
\[
 a_{\overline I}:=(\bar g_y)_{\overline I},\qquad
 a_I:=(g_y)_I+A_{I,:}(\bar x-\tilde x).
\]
Since $A\bar x-a\in K\subseteq K_i$, it also maximizes
$\inner{-\bar y}{s}$ over $K$. Equivalently,
$A\bar x-a=\Pi_K(A\bar x-a-\bar y)$. The nonexpansiveness
of $\mathrm I_m-\Pi_K$ therefore yields
\[
 \norm{A\bar x-\Pi_K(A\bar x-\bar y)}\le\norm{a}.
\]

\Needspace{10\baselineskip}
\smallskip\noindent\emph{(iii) Combining the estimates.}
The third component of $\cR(\bar w)$ is $\bar g_x$.
By the definition of $a$,
\[
 \norm{a-g_y}^2
 =\norm{(\bar g_y-g_y)_{\overline I}}^2
  +\norm{A_{I,:}(\bar x-\tilde x)}^2.
\]
Thus, by the triangle inequality and parts~\textup{(i)}
and~\textup{(ii)},
\[
 \begin{aligned}
 \norm{\cR(\bar w)}
 &\le\norm{(a,b,\bar g_x)}\\
 &\le\norm{g}+\norm{(a-g_y,b,\bar g_x-g_x)}\\
 &\le\norm{g}+
 \sqrt{\norm{\bar g-g}^2+\norm{A(\bar x-\tilde x)}^2+\norm{b}^2}\\
 &\le\sqrt{\norm{\cM}}\,\nm{w^k-\tilde w}
   +\sqrt{\norm{\cM}+\sigma\norm{A}^2+\sigma^{-1}}\,\rho.
 \end{aligned}
\]
Since $\cT_1\succeq0$, it follows from~\eqref{eq:preconditioner}
that
\[
 \norm{\cM}
 \ge\norm{[\,\sqrt{\sigma}A^*\ \ 0\ \ \sigma^{-1/2}\mathrm I_n\,]}^2
 =\norm{\sigma A^*A+\sigma^{-1}\mathrm I_n}
 =\sigma\norm{A}^2+\sigma^{-1}.
\]
This proves~\eqref{eq:sieved-kkt-conversion}.
By~\eqref{eq:dppa-motion-error}, \eqref{eq:dppm-scale}, and $k<k_{i+1}$,
\[
 \rho\le\frac{\sqrt{(1-\gamma)D_i}}{1+\gamma k_{i+1}}
 \le\frac{\sqrt{1-\gamma}\,d}{1+\gamma k}.
\]
Substituting this bound and~\eqref{eq:dppa-full}
into~\eqref{eq:sieved-kkt-conversion} yields~\eqref{eq:computed-lp-kkt}.

\smallskip\noindent\emph{Convergence.}
Since $\cM$ is fixed and Algorithm~\ref{alg:sieving-choose-boxes}
yields only finitely many pairs $(K_i,C_i)$,
Assumption~\ref{ass:resolvent-family} holds. If the algorithm
does not terminate, convergence follows from
Theorem~\ref{thm:target-convergence}.\qed
\end{proof}
\endgroup

\clearpage
\numberwithin{table}{section}

\section{Instance sizes before and after preprocessing}
\label{app:instance-sizes}
\begingroup
\setlength{\intextsep}{4pt}

\begin{table}[!htbp]
\centering\small
\caption{Constraint matrix sizes for the 25 network instances in Table~\ref{tab:main-global-network}.}
\label{tab:sizes-network}
\footnotesize\setlength{\tabcolsep}{1.7pt}
\renewcommand{\arraystretch}{0.85}
\begin{tabular*}{\linewidth}{@{}l@{\extracolsep{\fill}}rrrrrr@{}}
\hline\noalign{\vskip 1pt}
 & \multicolumn{3}{c}{Original} & \multicolumn{3}{c}{Preprocessed} \\
\cline{2-4}\cline{5-7}\noalign{\vskip 1.5pt}
Instance & Rows & Columns & Nonzeros & Rows & Columns & Nonzeros \\
\hline\noalign{\vskip 1pt}
16\_n14 & 16,384 & 262,144 & 524,288 & 16,384 & 261,876 & 523,752 \\
goto14\_256\_1 & 16,384 & 4,194,304 & 8,388,608 & 16,384 & 4,177,575 & 8,355,150 \\
goto14\_256\_2 & 16,384 & 4,194,304 & 8,388,608 & 16,384 & 4,177,635 & 8,355,270 \\
goto14\_256\_3 & 16,384 & 4,194,304 & 8,388,608 & 16,384 & 4,177,614 & 8,355,228 \\
goto14\_256\_4 & 16,384 & 4,194,304 & 8,388,608 & 16,384 & 4,177,694 & 8,355,388 \\
goto14\_256\_5 & 16,384 & 4,194,304 & 8,388,608 & 16,384 & 4,177,681 & 8,355,362 \\
goto16\_64\_1 & 65,536 & 4,194,304 & 8,388,608 & 65,536 & 4,194,003 & 8,388,006 \\
goto16\_64\_2 & 65,536 & 4,194,304 & 8,388,608 & 65,536 & 4,193,979 & 8,387,958 \\
goto16\_64\_3 & 65,536 & 4,194,304 & 8,388,608 & 65,536 & 4,193,978 & 8,387,956 \\
goto16\_64\_4 & 65,536 & 4,194,304 & 8,388,608 & 65,536 & 4,194,005 & 8,388,010 \\
goto16\_64\_5 & 65,536 & 4,194,304 & 8,388,608 & 65,536 & 4,193,982 & 8,387,964 \\
goto32\_512\_1 & 131,072 & 16,777,216 & 33,554,432 & 131,072 & 16,773,837 & 33,547,674 \\
goto32\_512\_2 & 131,072 & 16,777,216 & 33,554,432 & 131,072 & 16,773,732 & 33,547,464 \\
goto32\_512\_3 & 131,072 & 16,777,216 & 33,554,432 & 131,072 & 16,773,710 & 33,547,420 \\
goto32\_512\_4 & 131,072 & 16,777,216 & 33,554,432 & 131,072 & 16,773,857 & 33,547,714 \\
goto32\_512\_5 & 131,072 & 16,777,216 & 33,554,432 & 131,072 & 16,773,690 & 33,547,380 \\
i\_n13 & 8,192 & 741,455 & 1,482,910 & 8,192 & 739,744 & 1,479,488 \\
lo10 & 46,341 & 406,225 & 812,450 & 45,655 & 405,539 & 811,078 \\
long15 & 32,769 & 753,687 & 1,507,374 & 32,769 & 753,687 & 1,507,374 \\
netlarge1 & 47,700 & 8,001,358 & 16,002,716 & 45,783 & 7,238,600 & 14,477,200 \\
netlarge2 & 40,000 & 1,160,000 & 2,320,000 & 39,938 & 1,158,072 & 2,316,144 \\
netlarge3 & 40,000 & 4,676,000 & 9,352,000 & 38,510 & 4,489,018 & 8,978,036 \\
netlarge6 & 8,000 & 15,000,000 & 30,000,000 & 8,000 & 15,000,000 & 30,000,000 \\
square15 & 32,762 & 753,526 & 1,507,052 & 32,762 & 753,526 & 1,507,052 \\
wide15 & 32,769 & 753,687 & 1,507,374 & 32,769 & 753,687 & 1,507,374 \\
\hline
\end{tabular*}
\end{table}

\begin{table}[!htbp]
\centering\small
\caption{Constraint matrix sizes for the 18 MIPLIB~2017
relaxations considered in \mbox{Section~\ref{subsec:numerical-setup}}.
The instance below the horizontal line is excluded from
Tables~\ref{tab:main-global-miplib} and~\ref{tab:sieving-miplib}.}
\label{tab:sizes-miplib}
\footnotesize\setlength{\tabcolsep}{1.7pt}
\renewcommand{\arraystretch}{0.85}
\begin{tabular*}{\linewidth}{@{}l@{\extracolsep{\fill}}rrrrrr@{}}
\hline\noalign{\vskip 1pt}
 & \multicolumn{3}{c}{Original} & \multicolumn{3}{c}{Preprocessed} \\
\cline{2-4}\cline{5-7}\noalign{\vskip 1.5pt}
Instance & Rows & Columns & Nonzeros & Rows & Columns & Nonzeros \\
\hline\noalign{\vskip 1pt}
dlr1 & 1,735,470 & 9,142,907 & 18,365,107 & 781,958 & 746,820 & 2,495,673 \\
ivu06-big & 1,177 & 2,277,736 & 23,125,770 & 1,177 & 2,234,925 & 22,826,930 \\
ivu59 & 3,436 & 2,569,996 & 36,186,332 & 3,425 & 2,565,079 & 36,141,085 \\
kottenpark09 & 325,547 & 2,893,026 & 13,085,485 & 64,881 & 433,745 & 1,702,388 \\
neos-2991472-kalu & 18,170 & 12,105 & 13,709,358 & 1,756 & 1,249 & 1,064,544 \\
neos-3208254-reiu & 9,464,908 & 3,154,336 & 25,080,218 & 4,806,049 & 1,598,339 & 12,751,143 \\
neos-3740487-motru & 4,936,372 & 1,689,612 & 26,433,474 & 241,574 & 107,461 & 1,071,760 \\
neos-4332801-seret & 19,912,111 & 20,682,487 & 47,513,027 & 26,436 & 10,059 & 64,597 \\
neos-4332810-sesia & 19,912,111 & 20,682,487 & 47,513,027 & 26,436 & 10,059 & 64,597 \\
neos-4535459-waipa & 163,001 & 961,401 & 256,963,402 & 163,001 & 960,402 & 256,962,403 \\
neos-4545615-waita & 345,152 & 654,950 & 10,670,186 & 4,290 & 53,216 & 1,452,325 \\
nucorsav & 1,812,472 & 55,410 & 26,170,428 & 1,765,831 & 52,184 & 26,077,141 \\
scpn2 & 5,000 & 1,000,000 & 12,500,000 & 5,000 & 125,232 & 1,680,159 \\
square41 & 40,160 & 62,234 & 13,566,426 & 1,754 & 23,828 & 554,719 \\
square47 & 61,591 & 95,030 & 27,329,856 & 2,294 & 35,733 & 939,081 \\
t11nonreg & 27,375 & 4,596,905 & 46,841,437 & 19,835 & 3,272,659 & 23,811,720 \\
usafa & 1,377,561 & 228,648 & 16,485,102 & 212,672 & 206,313 & 2,948,536 \\
\hline\noalign{\vskip 1pt}
a2864-99blp & 22,117 & 200,787 & 20,078,717 & 121 & 27 & 804 \\
\hline
\end{tabular*}
\end{table}

\begin{table}[!htbp]
\centering\small
\caption{Constraint matrix sizes for the 11 LP instances
introduced by Applegate et~al.~\cite{applegate2026pdlp}.
The four instances below the horizontal line are excluded from
Tables~\ref{tab:main-global-oliver} and~\ref{tab:sieving-oliver}.
Dashes indicate that the original
matrix exceeds the solver's indexing limit.}
\label{tab:sizes-hinder}
\footnotesize\setlength{\tabcolsep}{2.8pt}
\renewcommand{\arraystretch}{1.08}
\resizebox{\linewidth}{!}{%
\begin{tabular}{@{}l@{\hspace{8pt}}rrrrrr@{}}
\hline\noalign{\vskip 1pt}
 & \multicolumn{3}{c}{Original} & \multicolumn{3}{c}{Preprocessed} \\
\cline{2-4}\cline{5-7}\noalign{\vskip 1.5pt}
Instance & Rows & Columns & Nonzeros & Rows & Columns & Nonzeros \\
\hline\noalign{\vskip 1pt}
mediterranean-shipping & 7,490,593 & 208,479,461 & 628,927,462 & 7,490,593 & 208,479,461 & 628,927,462 \\
production-inventory & 4,650,850 & 18,270,600 & 500,049,700 & 4,620,648 & 13,634,899 & 54,477,205 \\
qap-tho-150 & 6,705,300 & 249,783,750 & 1,005,795,000 & 1,735,690 & 62,697,750 & 252,514,500 \\
qap-wil-100 & 1,980,200 & 49,015,000 & 198,020,000 & 241,615 & 4,605,000 & 18,658,500 \\
supply-chain & 2,210,100 & 201,000,100 & 403,000,100 & 2,210,077 & 200,997,800 & 402,995,500 \\
tsp-gaia-10m & 17,016,681 & 60,601,996 & 475,701,996 & 17,016,423 & 60,601,996 & 475,692,725 \\
world-shipping & 15,304,282 & 228,867,510 & 688,658,522 & 15,304,282 & 228,867,510 & 688,658,522 \\
\hline\noalign{\vskip 1pt}
design-match & 22,000,135 & 40,000,000 & 2,760,000,000 & --- & --- & --- \\
heat-source-easy & 15,625,000 & 31,628,008 & 125,000,000 & 700 & 300 & 210,000 \\
heat-source-hard & 15,625,000 & 31,628,008 & 125,000,000 & 100 & 500 & 50,000 \\
tsp-gaia-100m & 162,934,799 & 1,184,557,727 & 6,337,834,450 & --- & --- & --- \\
\hline
\end{tabular}}
\end{table}
\FloatBarrier
\endgroup

\end{document}